\documentclass[11pt]{amsart}
\usepackage[margin=1in]{geometry}
\usepackage[all]{xy}
\usepackage{graphicx}
\usepackage[foot]{amsaddr}

\usepackage{amsmath,amsthm,amssymb,amsfonts,color,latexsym}
\usepackage{geometry} 
\usepackage{mathtools}       
\usepackage{graphicx}
\usepackage{bm}
\usepackage[enableskew]{youngtab}
\usepackage{ytableau,tikz,varwidth}
\ytableausetup{mathmode, boxsize=.17in}
\usetikzlibrary{arrows.meta}
\usepackage{mathrsfs}
\usepackage{hyperref}
\usepackage{comment}

\newcommand{\Fl}{\mathrm{Fl}}
\newcommand{\Gr}{\mathrm{Gr}}
\newcommand{\F}{\mathfrak{F}}

\newtheorem{theorem}{Theorem}
\newtheorem{prop}[theorem]{Proposition}
\newtheorem{algorithm}[theorem]{Algorithm}
\newtheorem{corollary}[theorem]{Corollary}
\newtheorem{lemma}[theorem]{Lemma}

\theoremstyle{definition}

\newtheorem{definition}[theorem]{Definition}
\newtheorem{remark}[theorem]{Remark}
\newtheorem{example}[theorem]{Example}

\numberwithin{theorem}{section}

\newcommand{\akplus}{A$^{k+}$ }
\newcommand{\bkplus}{B$^{k+}$ }
\newcommand{\coswitch}{\mathrm{coswitch}}
\newcommand{\dcomplete}{$d$\textendash complete }
\newcommand{\switch}{\mathrm{switch}}

\title{On extending (co)switching to $d$--complete posets}

\author{Kelsey Brown} 
\author{Maria Gillespie}
\email{KelseyMinna.Brown@colostate.edu, Maria.Gillespie@colostate.edu}
\address{Colorado State University}
\thanks{Both authors partially supported by the Simons Foundation.}

\date{\today}

\begin{document}

\begin{abstract}
In the 1990's, Proctor classified the \textit{$d$-complete posets}, which correspond to $\lambda$-minuscule elements of Weyl groups of simply laced Kac--Moody algebras. These have the Jeu de Taquin property for the natural generalization of standard Young tableaux theory to posets.

We define a notion of highest weight tableaux for several infinite families of $d$-complete posets, in a way that corresponds to the natural generalization of Haiman's dual equivalence classes.  These constructions allow us to develop local algorithms for \textit{coswitching} pairs of tableaux on these families, a coplactic version of tableau switching that, in the known setting of types A and B, connects naturally to Schubert calculus, crystals, and promotion and evacuation. 
\end{abstract}

\maketitle

\section{Introduction}

In this paper we generalize several combinatorial operations on Young tableaux to (certain families of) \textit{$d$-complete posets}, as classified by Proctor \cite{Proctor-Classification}.  The original motivation for $d$-complete posets comes from Lie theory, as they correspond to the \textit{$\lambda$-minuscule} elements of simply laced Weyl groups, where $\lambda$ is a dominant weight in the corresponding Kac--Moody algebra.  They can also be defined in terms of the \textit{heap} construction studied by Stembridge  \cite{heaps}, which constructs a $d$-complete poset out of certain types of reduced words in the Weyl group.

Combinatorially, $d$-complete posets can be defined by either local properties, or as tree structures connecting the 15 types of ``slant irreducible'' posets in all possible ways.  For the purposes of this paper, the most important property of $d$-complete posets is that the \textit{jeu de taquin}, or JDT, procedure is well-defined, as shown in \cite{welldefined}.  

\begin{figure}[h]
    \centering
     \begin{tikzpicture}
        \node (bot) at (0,0) {$\bullet$};
        \node [above left of=bot] (left1) {$\bullet$};
        \node [above right of=bot] (left2) {$\bullet$};
        \node [above left of=left1] (up1) {$2$};
        \node [above right of=left1] (up2) {$1$};
        \node [above right of=left2] (up3) {$3$};
        \node [above of = left1] (mid) {$4$};
        \draw (up1) -- (left1) -- (bot) -- (left2);
        \draw (up2) -- (left2) -- (up3);
        \draw (mid) -- (left1) -- (up2);
    \end{tikzpicture}
    \hspace{0.2cm}\raisebox{1cm}{$\rightarrow$}\hspace{0.2cm}
     \begin{tikzpicture}
        \node (bot) at (0,0) {$\bullet$};
        \node [above left of=bot] (left1) {$1$};
        \node [above right of=bot] (left2) {$\bullet$};
        \node [above left of=left1] (up1) {$2$};
        \node [above right of=left1] (up2) {$\bullet$};
        \node [above right of=left2] (up3) {$3$};
        \node [above of = left1] (mid) {$4$};
        \draw (up1) -- (left1) -- (bot) -- (left2);
        \draw (up2) -- (left2) -- (up3);
        \draw (mid) -- (left1) -- (up2);
    \end{tikzpicture}
    \hspace{0.2cm}\raisebox{1cm}{$\rightarrow$}\hspace{0.2cm}
     \begin{tikzpicture}
        \node (bot) at (0,0) {$\bullet$};
        \node [above left of=bot] (left1) {$1$};
        \node [above right of=bot] (left2) {$3$};
        \node [above left of=left1] (up1) {$2$};
        \node [above right of = left1] (up2) {$\bullet$};
        \node [above right of = left2] (up3) {$\bullet$};
        \node [above of = left1] (mid) {$4$};
        \draw (up1) -- (left1) -- (bot) -- (left2);
        \draw (up2) -- (left2) -- (up3);
        \draw (mid) -- (left1) -- (up2);
    \end{tikzpicture}
\hspace{0.2cm}    \raisebox{1cm}{$\rightarrow$}\hspace{0.2cm}
     \begin{tikzpicture}
        \node (bot) at (0,0) {$1$};
        \node [above left of=bot] (left1) {$2$};
        \node [above right of=bot] (left2) {$3$};
        \node [above left of=left1] (up1) {$\bullet$};
        \node [above right of = left1] (up2) {$\bullet$};
        \node [above right of = left2] (up3) {$\bullet$};
        \node [above of = left1] (mid) {$4$};
        \draw (up1) -- (left1) -- (bot) -- (left2);
        \draw (up2) -- (left2) -- (up3);
        \draw (mid) -- (left1) -- (up2);
    \end{tikzpicture}
   \caption{The jeu de taquin procedure on a labeling by $1,2,3,4$ of the difference of two order ideals in a poset of size $4$.
   }
    \label{fig:JDT-poset}
\end{figure}
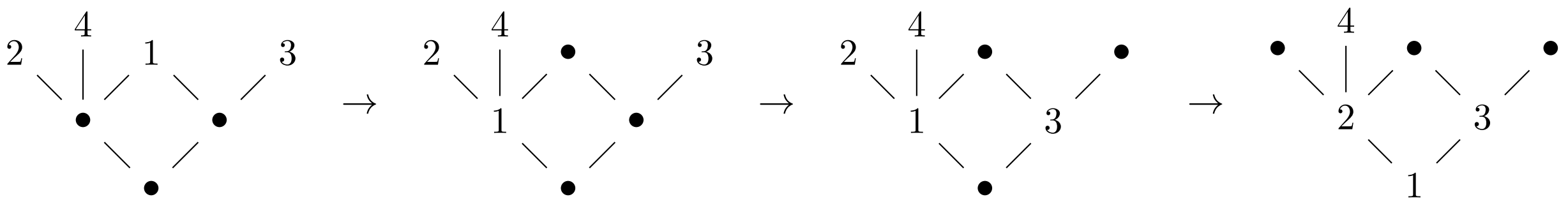

In particular, suppose we start with an order-compatible labeling by $1,2,\ldots,n$ of the difference of two order ideals $\lambda/\mu$ in the poset (where $|\lambda/\mu|=n$), and play the following game: choose a maximal element $x$ of the smaller order ideal $\mu$, and at each step, slide the smallest label on a node $x_1$ that covers $x$ onto $x$, and then slide the smallest label on a node $x_2$ covering $x_1$ onto $x_1$, and so on.  Then choose a new maximal element of the unlabled nodes and repeat this pattern.  Then we say \textbf{JDT is well-defined} if the result is independent of the choices of maximal elements $x$ at each step.  An example is shown in Figure \ref{fig:JDT-poset}, and one can check that in this example, if we slid into the right dot first, the result in the end would be the same.

Note that while $d$-complete posets all have well-defined JDT, not every poset that has well-defined JDT is $d$-complete, as shown via some examples at \cite{posetatlas}.

Our main results are as follows.  We first show that tableaux switching as defined in \cite{BenkartSottileStroomer}, as well as Haiman's notion of dual equivalence, naturally extend to arbitrary posets and we state some basic results that hold in general.  We then define \textbf{coswitching}, or \textit{coplactic switching}, on $d$-complete posets to be the conjugation of switching by JDT rectification, following the definitions considered in \cite{bigpaper,1box_b,1box_a} (and defined here in Section \ref{sec:background}), and provide local algorithms for coswitching on several infinite families of $d$-complete posets.  Besides generalizing coswitching itself, the algorithms necessitate the creation of a natural notion of semistandard and ballot tableaux for $d$-complete posets, which is an open problem in general.  We summarize these results as follows.

\begin{theorem} \label{thm:main}
    We can define a notion of highest weight tableaux that yields a natural local algorithm for coswitching on the following $d$-complete posets:
\begin{itemize}
    \item \textbf{Trees.}
    \item \textbf{Type \akplus and \bkplus}: The posets formed by adding a ``tail'' to a type A or type B poset.
    \item \textbf{Bouquets}: The poset formed by identifying the minimum elements of several type \akplus or \bkplus posets.
    \item A \textbf{slant sum of two type A posets} (with an arbitrarily long ``bridge'') for coswitching with a single box.
\end{itemize}
\end{theorem}

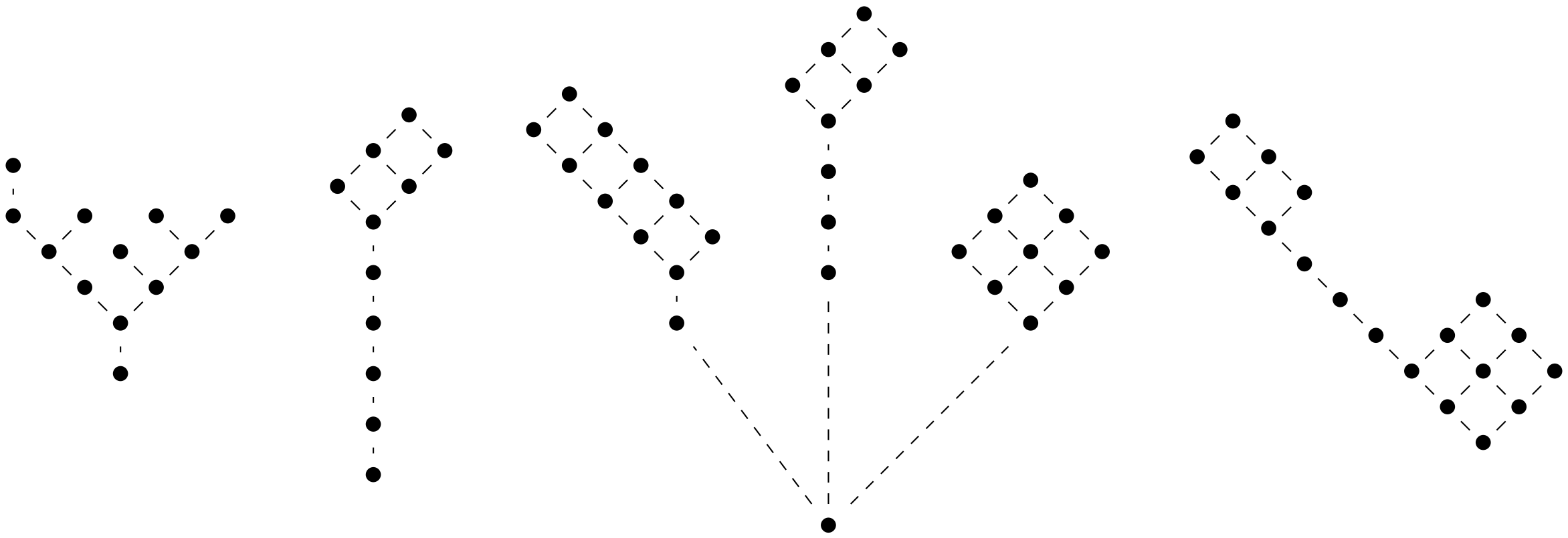
\begin{figure}
    \centering

    \begin{tikzpicture}[node distance=0.5cm and 0.5cm]
        \node at (0,-1.5) (bottom) {$\bullet$};
        \node [above of=bottom] (r0) {$\bullet$};
        \node [above left of=r0] (r11) {$\bullet$};
        \node [above left of=r11] (r21) {$\bullet$};
        \node [above left of=r21] (r31) {$\bullet$};
        \node [above of=r31] (r4) {$\bullet$};
        \node [above right of=r0] (r12) {$\bullet$};
        \node [above left of=r12] (r22) {$\bullet$};
        \node [above right of=r12] (r23) {$\bullet$};
        \node [above left of=r23] (r33) {$\bullet$};
        \node [above right of=r23] (r34) {$\bullet$};
        \node [above right of=r21] (r32) {$\bullet$};

        \draw (bottom) -- (r0) -- (r11) -- (r21) -- (r31) -- (r4);
        \draw (r21) -- (r32);
        \draw (r0) -- (r12) -- (r22);
        \draw (r12) -- (r23) -- (r33);
        \draw (r23) -- (r34);

        \node at (2.5,-0.5) (booottom) {$\bullet$};
        \node [above of=booottom] (rrr1) {$\bullet$};
        \node [above left of=rrr1] (rrr21) {$\bullet$};
        \node [above right of=rrr1] (rrr22) {$\bullet$};
        \node [above right of=rrr21] (rrr31) {$\bullet$};
        \node [above right of=rrr22] (rrr32) {$\bullet$};
        \node [above right of=rrr31] (toop) {$\bullet$};
        \node [below of=booottom] (b1) {$\bullet$};
        \node [below of=b1] (b2) {$\bullet$};
        \node [below of=b2] (b3) {$\bullet$};
        \node [below of=b3] (b4) {$\bullet$};
                
        \draw (b4) -- (b3) -- (b2) -- (b1) --(booottom) -- (rrr1) -- (rrr21) -- (rrr31) -- (toop);
        \draw (rrr1) -- (rrr22) -- (rrr31);
        \draw (rrr22) -- (rrr32) -- (toop);
        

        \node (boottom) at (7,0) {$\bullet$};
        \node [above of=boottom] (t1) {$\bullet$};
        \node [above of=t1] (t2) {$\bullet$};
        \node [above left of=t2] (rr11) {$\bullet$};
        \node [above right of=t2] (rr12) {$\bullet$};
        \node [above right of=rr11] (rr21) {$\bullet$};
        \node [above right of=rr12] (rr22) {$\bullet$};
        \node [above right of=rr21] (top) {$\bullet$};
        \node [below of=boottom] (extra boottom) {$\bullet$};

        \draw (boottom)--(t1)--(t2)--(rr11)--(rr21)--(top);
        \draw (t2)--(rr12)--(rr21);
        \draw (rr12)--(rr22)--(top);            \draw (extra boottom)--(boottom);

        \node (bottom2) at (9,-1) {$\bullet$};
        \node [above left of=bottom2] (row11) {$\bullet$};
        \node [above right of=bottom2] (row12){$\bullet$};
        \node [above left of=row11] (row21) {$\bullet$};
        \node [above right of=row11] (row22) {$\bullet$};
        \node [above right of=row12] (row23) {$\bullet$};
        \node [above right of=row21] (row31) {$\bullet$};
        \node [above right of=row22] (row32) {$\bullet$};
        \node [above right of=row31] (top2) {$\bullet$};

        \draw (bottom2)--(row11)--(row21)--(row31)--(top2);
        \draw (row11)--(row22)--(row31);
        \draw (bottom2)--(row12)--(row22)--(row32)--(top2);
        \draw (row12)--(row23)--(row32);

        \node (bottom3) at (5.5,-0.5) {$\bullet$};
        \node [above left of=bottom3] (roow11) {$\bullet$};
        \node [above right of=bottom3] (roow12) {$\bullet$};
        \node [above left of=roow11] (roow21) {$\bullet$};
        \node [above right of=roow11] (roow22) {$\bullet$};
        \node [above left of=roow21] (roow31) {$\bullet$};
        \node [above right of=roow21] (roow32) {$\bullet$};
        \node [above left of=roow31] (roow41) {$\bullet$};
        \node [above right of=roow31] (roow42) {$\bullet$};
        \node [above right of=roow41] (top3) {$\bullet$};
        \node [below of=bottom3] (eb1) {$\bullet$};

        \draw (eb1)--(bottom3)--(roow11)--(roow21)--(roow31)--(roow41)--(top3);
        \draw (bottom3)--(roow12)--(roow22)--(roow32)--(roow42)--(top3);
        \draw (roow11)--(roow22);
        \draw (roow21)--(roow32);
        \draw (roow31)--(roow42);

        \node (total bottom) at (7,-3) {$\bullet$};

        \draw[dashed] (total bottom)--(eb1);
        \draw[dashed] (total bottom)--(bottom2);
        \draw[dashed] (total bottom)--(extra boottom);


        \node at (11,1) (stop) {$\bullet$};
        \node [below left of=stop] (s11) {$\bullet$};
        \node [below right of=stop] (s12) {$\bullet$};
        \node [below right of=s11] (s21) {$\bullet$};
        \node [below right of=s12] (s22) {$\bullet$};
        \node [below right of=s21] (s3) {$\bullet$};
        \node [below right of=s3] (s4) {$\bullet$};
        \node [below right of=s4] (s5) {$\bullet$};
        \node [below right of=s5] (s6) {$\bullet$};
        \node [below right of=s6] (s71) {$\bullet$};
        \node [above right of=s71] (s81) {$\bullet$};
        \node [above right of=s81] (s9) {$\bullet$};
        \node [below right of=s9] (s82) {$\bullet$};
        \node [below right of=s82] (s73) {$\bullet$};
        \node [below left of=s82] (s72) {$\bullet$};
        \node [below right of=s71] (s101) {$\bullet$};
        \node [below right of=s72] (s102) {$\bullet$};
        \node [below right of=s101] (s111) {$\bullet$};

        \draw (stop) -- (s11) -- (s21) -- (s3) -- (s4) -- (s5) -- (s6) -- (s71) -- (s101) -- (s111) -- (s102) -- (s73) -- (s82) -- (s9) -- (s81) -- (s71);
        \draw (s101) -- (s72) -- (s81);
        \draw (s102) -- (s72) -- (s82);
        \draw (stop) -- (s12) -- (s21);
        \draw (s3) -- (s22) -- (s12);
    \end{tikzpicture}

    \caption{An illustration of the types of $d$-complete posets listed in Theorem \ref{thm:main}.  From left to right, we have a tree, a type \akplus poset, a bouquet, and a slant sum of two type A posets (where we technically slant sum with several one-element posets before reaching the second type A poset).}
    \label{fig:main}
\end{figure}

Examples of these posets are shown in Figure \ref{fig:main}.  Here, the Hasse diagram of a ``type A poset'' is a rectangular grid rotated diagonally, and a ``type B poset'' is half (vertically) of a square type A poset, including the middle elements.

\subsection{Geometric connections and motivation}

Besides being a natural combinatorial operation to explore, the construction of coswitching connects directly to geometry, specifically within the framework of Schubert calculus.  As background, we first briefly illustrate how $\lambda$-minuscule elements relate to the type A Grassmannian.  In type A, the Kac--Moody algebra is the Lie algebra $\mathfrak{gl}_n$, and the dominant weights $\lambda$ correspond to partitions $(\lambda_1,\ldots,\lambda_n)$, thought of as $\lambda_1e_1+\cdots +\lambda_n e_n$ where $e_1,\ldots,e_n$ are vectors spanning the weight space with $e_1+\cdots+e_n=0$. Thus we can assume $\lambda_n=0$, and the simple roots are $\alpha_i=e_i-e_{i-1}$.  Then a permutation $w$ is \textbf{$\lambda$-minuscule} if, when $w$ is written as a product of transpositions $s_{i_1}\cdots s_{i_m}$ (or in general, simple reflections), we have $$s_{i_j}\cdots s_{i_m}\lambda = \lambda- \alpha_{i_j}-\cdots -\alpha_{i_m}$$ for all $j$.

Then, the partitions $\lambda$ that give rise to minuscule elements $w$ whose associated poset is connected are precisely the fundamental weights $\lambda=(1^k,0^{n-k})$, and in these cases $w$ must be a Grassmannian permutation - when written in one line notation, it has a single descent at position $k$.  These are the permutations whose Schubert variety $X_w$ in the flag variety $\Fl_n$ correspond to the Grassmannian Schubert variety $X_\mu\subseteq \Gr(k,n)$, where $\mu$ is the partition corresponding to $w$ under the bijection described in \cite{Fulton}.  Moreover, the heap of $w$ is precisely the poset corresponding to $\mu$ as a Young diagram, as we will describe below in Section \ref{sec:background}. 

Generalizing beyond type A, the $\lambda$-minuscule elements correspond to generalizations of Grassmannian Schubert varieties in general flag varieties over simply laced Kac--Moody algebras.  For a general introduction to Kac--Moody flag varieties, see \cite{Kumar}.

Our motivation for studying coswitching on $d$-complete posets first arose from the context of real Schubert calculus.  The Shapiro--Shapiro conjecture, proven by Mukhin--Tarasov--Varchenko \cite{MTV} and later again by Levinson and Purbhoo \cite{betterproof}, states that if one chooses complete flags $\mathcal{F}_1,\ldots,\mathcal{F}_r$ that are maximally tangent to the rational normal curve $(1:t:t^2\cdots:t^{n-1})$ at points $t_1,\ldots,t_r$, and partitions $\lambda_1,\ldots,\lambda_r$ with $\sum_i |\lambda_i|=k(n-k)$, then the intersection of the Schubert varieties $\bigcap X_i(\mathcal{F}_i)$ consists of distinct real points indexed by chains of Littlewood--Richardson tableaux in a $k\times (n-k)$ rectangle.  If one of the $\lambda_i$, say $\lambda_r$, is taken to be a single box, then varying $t_r$ and considering all intersections forms a smooth variety known as a \textit{Schubert curve} \cite{Levinson_2017}. 

When $t_r$ crosses one of the other points, the wall-crossing procedure due to Speyer can be computed via tableaux switching \cite{speyer}.  Gillespie and Levinson \cite{1box_a} used this connection to show that much of the geometry of the real Schubert curve, including identifying its connected components and its genus, can be obtained via the coswitching procedure on type A highest weight tableaux.  They derived a local algorithm for coswitching by a single box, and established connections to the $K$-theory of the Grassmannian as well.

In \cite{bigpaper}, the first author and Moran extended these rules to local algorithms for coswitching any pair of highest weight tableaux in both type A and type B.  Given that one can define coswitching whenever JDT is well-defined, it is natural to ask whether these algorithms can be extended to all $d$-complete posets.  However, it is not yet known whether a Shapiro--Shapiro type theorem holds in other Lie types, and it would be interesting to investigate whether the same story holds for all simply laced Kac--Moody settings.  

Much of Schubert calculus has already been generalized to (many instances of) $d$-complete posets as follows. Thomas and Yong \cite{connectionstoschubert} considered the case of \textit{self dual} slant irreducible d-complete posets, which correspond to \textit{(co)minuscule Grassmannians}.  They showed that the structure coefficients in their cohomology can be enumerated using JDT theory on the corresponding posets.

Chaput and Perrin \cite{chaput} generalized Thomas and Yong's work to any ``slant finite-dimensional'' d-complete poset, that is, a slant sum of irreducibles coming from finite dimensional Lie algebras rather than general (possibly infinite dimensional) Kac--Moody algebras. They also conjectured that it holds in general.  It is of note that the posets we consider in Theorem \ref{thm:main} are all slant finite-dimensional, and so by Chaput and Perrin's theorem, the study of JDT algorithms on such posets is indeed directly relevant to Schubert calculus.

\subsection{Outline}

The paper is structured as follows.  In section \ref{sec:background}, we recall the basic operations of tableau switching, dual equivalence, and coswitching, and generalize some of the fundamental results to the setting of arbitrary (or $d$-complete) posets.  In Section \ref{sec:trees}, we state and prove our coswitching algorithm on arbitrary rooted trees.  In Sections \ref{sec:akplus}, \ref{sec:bouquets}, and \ref{sec:slant}, we address type \akplus and \bkplus\hspace{-0.2cm} , bouquets, and a slant sum of two type A posets respectively.  We discuss further avenues for research in Section \ref{sec:future-work}.

\subsection{Acknowledgments}

We are grateful to Jake Levinson, Alejandro Morales, Derek Moran, Oliver Pechenik, and Alex Yong for insightful conversations pertaining to this work.

No Artificial Intelligence was used in either the research or the writing of this paper.

\section{Posets and basic operations}\label{sec:background}

We reference \cite{EC1} for the basic notation for posets and briefly recall some of the essentials here.  A \textbf{poset}, or partially ordered set, is a set $P$ along with a partial ordering $\le$, a binary relation satisfying the reflexive, antisymmetric, and transitive properties.  We draw posets using their \textbf{Hasse diagram}, a graph with one node for each element of $P$ and with edges connecting $x,y$ if $y$ \textbf{covers} $x$, that is, if $x<y$ and if $x\le z\le y$ then either $z=x$ or $z=y$.  We use the convention that the increasing direction of the Hasse diagram is upwards, so if $y$ covers $x$ then $y$ is drawn above $x$ in the diagram.

Our posets will primarily be thought of as generalizing the ``type A'' rectangular posets that are used implicitly for the combinatorics of Young tableaux, especially for computations in the type A Grassmannian.

\begin{example}
    The grid of unit squares in the first quadrant in the plane (indexed by pairs of positive integers $(i,j)$) forms a poset as follows.  We define $P=\mathbb{Z}_{> 0}\times \mathbb{Z}_{> 0}$, with the partial ordering $(i,j)\le (i',j')$ if $i\le i'$ and $j\le j'$.  In particular, the covering relations are $(i,j)<(i+1,j)$ and $(i,j)<(i,j+1)$. 

    This induces a partial ordering on any rectangular grid, which is also called a type A poset.  An example of a type A poset and its associated Hasse diagram are shown below.
   \begin{center}
         $\raisebox{1cm}{\Yboxdim27pt\young(\nonumber\nonumber\nonumber\nonumber,{{(2,1)}}{{(2,2)}}\nonumber\nonumber,{{(1,1)}}{{(1,2)}}{{(1,3)}}\nonumber)}$ 
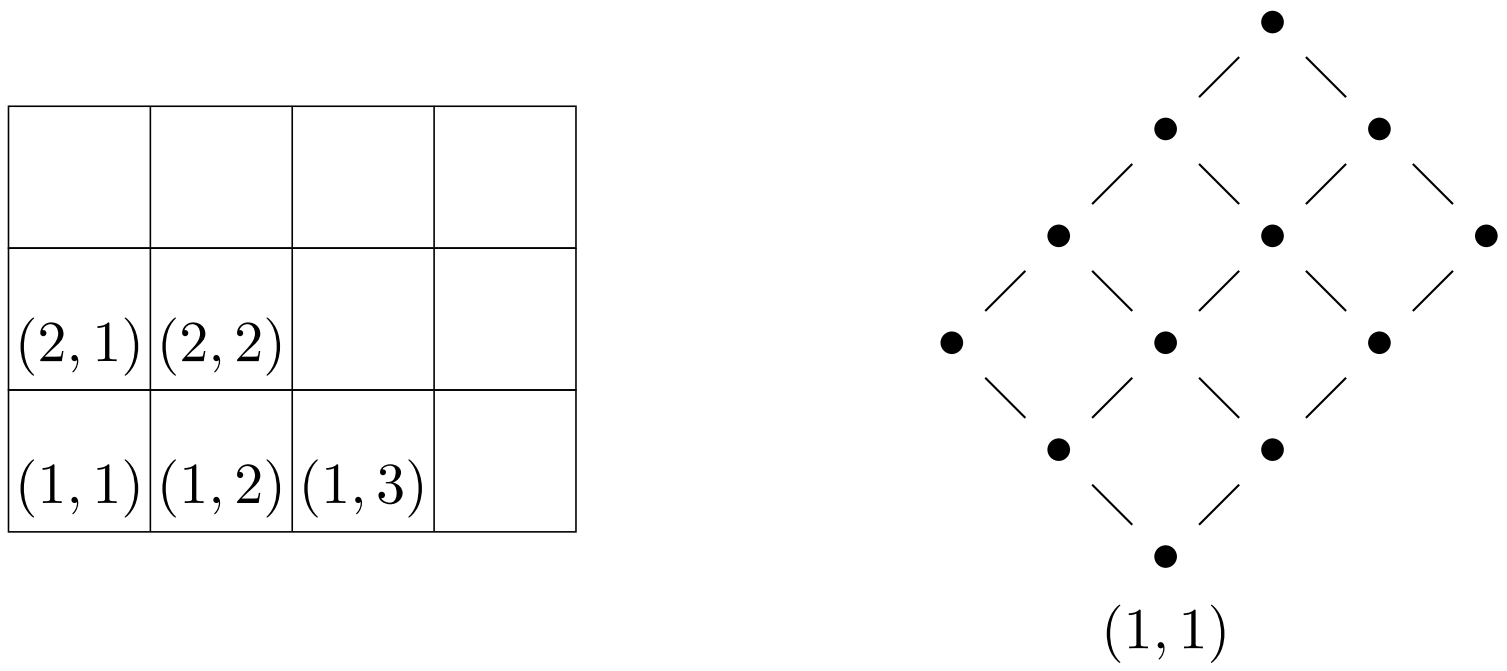
\hspace{2cm}  
    \begin{tikzpicture}
        \node at (0,0) (bottom) {$\bullet$};
        \node [above left of=bottom] (r11) {$\bullet$};
        \node [above right of=bottom] (r12) {$\bullet$};
        \node [above left of=r11] (r20) {$\bullet$};
        \node [above right of=r11] (r21) {$\bullet$};
        \node [above right of=r12] (r22) {$\bullet$};
        \node [above right of=r21] (top) {$\bullet$};
        \node [above right of=r20] (r30) {$\bullet$};
        \node [above right of=r30] (r40) {$\bullet$};
        \node [above right of=r22] (r33) {$\bullet$};
        \node [above right of=top] (r41) {$\bullet$};
        \node [above right of=r40] (newtop) {$\bullet$};
        \draw (bottom) -- (r11) -- (r21) -- (top);
        \draw (bottom) -- (r12) -- (r21);
        \draw (r12) -- (r22) -- (top);
        \draw (r11) -- (r20) -- (r30) -- (r40) -- (newtop);
        \draw (r21) -- (r30);
        \draw (r22) -- (r33) -- (r41) -- (newtop);
        \draw (top) -- (r40);
        \draw (top) -- (r41);

        \node at (0,-.5) {$(1,1)$};
        \end{tikzpicture}
    \end{center}
\end{example}

\subsection{Switching on posets}

We now extend the notation and some results of Benkart, Sottile, and Stroomer \cite{BenkartSottileStroomer} on tableau switching to the general setting of poset labelings.  

\begin{definition}
    Let $P$ be a poset.  A \textbf{(standard) perforated labeling $S$ of $P$} is way of labeling some nodes of $P$ with distinct integers such that if $p,p'\in P$ and $p<p'$, then the label on $p$ is less than the label on $p'$.      A $\textbf{perforated pair of shape $P$}$ is a pair of perforated labelings $S$ and $T$ such that $S\sqcup T=P$.
\end{definition}

\begin{definition}
    Let $S$ be a perforated labeling of a poset $P$, and suppose a node of $P$ labeled with an integer $s$ is less than an empty node of $P$. We say switching $s$ and this empty node $\textbf{expands}$ $S$ if switching their positions produces another perforated labeling. Similarly, if the node labeled with $s$ was greater than an empty node, we say switching them $\textbf{contracts}$ $S$ if switching their positions produces another perforated labeling.
\end{definition}

\begin{definition}
    A \textbf{switch} of two entries in a perforated pair $S\sqcup T$ is valid if it simultaneously expands $S$ and contracts $T$.
\end{definition}

\begin{example}
Let $\color{red}{S}$ and $\underline{\color{blue}{T}}$ be perforated labelings on $P$ such that $\color{red}{S}\sqcup\underline{\color{blue}{T}}$ is a perforated pair of shape $P$. The following is an example of a valid switch, as it expands $\color{red}{S}$ and contracts $\underline{
\color{blue}{T}}$:
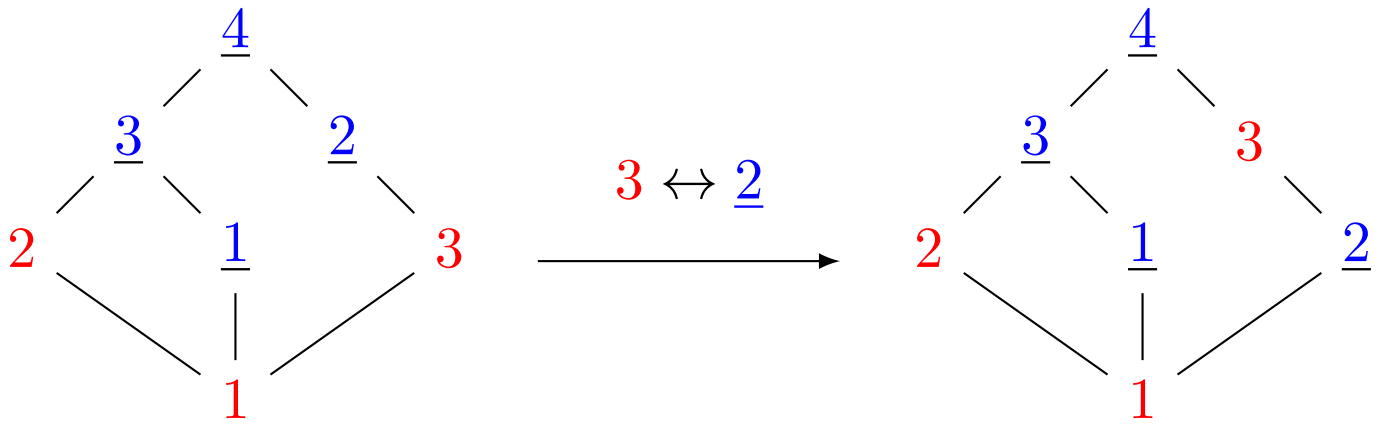
    \begin{center}
        \begin{tikzpicture}
            \node (four two) at (0,0) {\underline{$\color{blue}{4}$}};
            \node [below left of=four two] (three two) {\underline{$\color{blue}{3}$}};
            \node [below right of=four two] (two two) {\underline{$\color{blue}{2}$}};
            \node [below right of=three two] (one two) {\underline{$\color{blue}{1}$}};
            \node [below left of=three two] (two one) {$\color{red}{2}$};
            \node [below right of=two two] (three one) {$\color{red}{3}$};
            \node [below of=one two] (one one) {$\color{red}{1}$};
            \draw (four two) -- (three two) -- (two one) -- (one one);
            \draw (three two) -- (one two) -- (one one);
            \draw (four two) -- (two two) -- (three one) -- (one one);

            \node at (3,-1) {$\color{red}{3} \color{black}\leftrightarrow\underline{\color{blue}{2}}$};
            \draw[-{latex}] (2,-1.5) -- ++(2,0);

            \node (four two) at (6,0) {\underline{$\color{blue}{4}$}};
            \node [below left of=four two] (three  two) {\underline{$\color{blue}{3}$}};
            \node [below right of=four two] (two two) {$\color{red}{3}$};
            \node [below right of=three two] (one two) {\underline{$\color{blue}{1}$}};
            \node [below left of=three two] (two one) {$\color{red}{2}$};
            \node [below right of=two two] (three one) {\underline{$\color{blue}{2}$}};
            \node [below of=one two] (one one) {$\color{red}{1}$};
            \draw (four two) -- (three two) -- (two one) -- (one one);
            \draw (three two) -- (one two) -- (one one);
            \draw (four two) -- (two two) -- (three one) -- (one one);
        \end{tikzpicture}
    \end{center}
\end{example}

    A \textbf{straight shape within a poset $P$} is an order ideal $\lambda$ in $P$. A \textbf{skew shape in $P$} is a set of entries of the form $\lambda\setminus\mu$ where $\mu\subseteq \lambda$ are straight shapes.  We notate the skew shape $\lambda/\mu$ to match with partition notation.
    
\begin{definition}
    Suppose $\mu$ and $\nu$ are skew shapes in a poset $P$ such that $\mu\cap\nu=\emptyset$. We say $\nu$ \textbf{extends} $\mu$ if $\mu\sqcup\nu$ is a skew shape in $P$.
\end{definition}

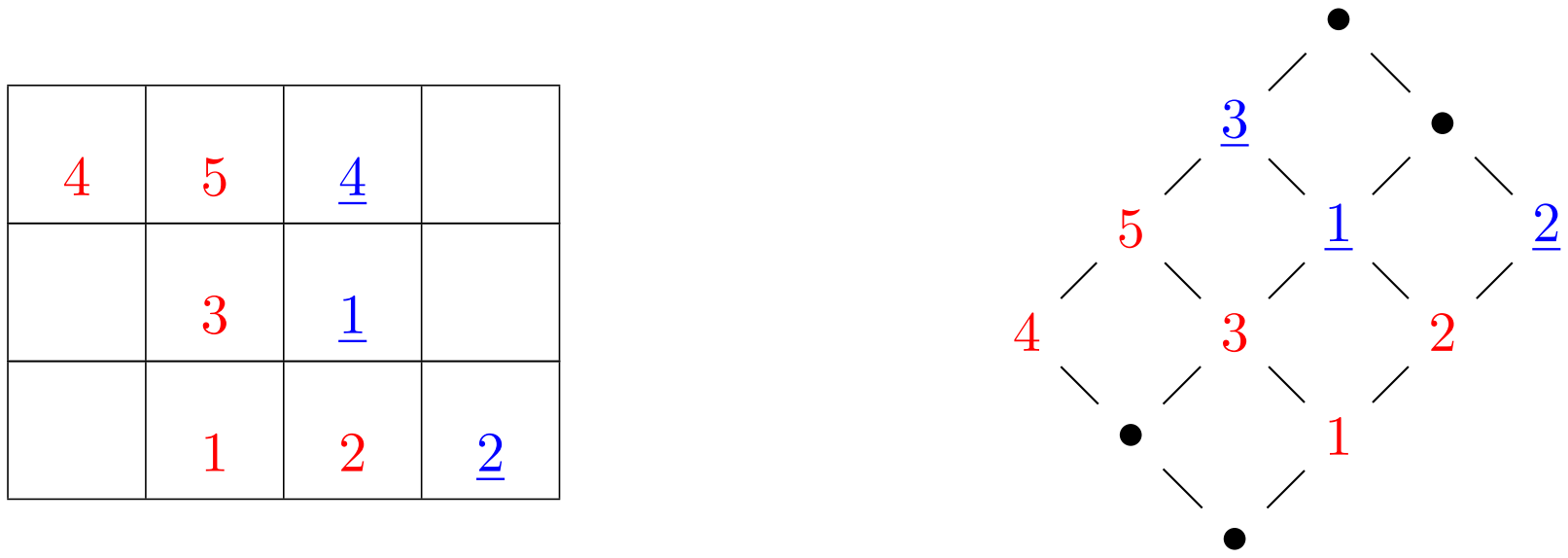
\begin{figure}
    \begin{center}
        $\raisebox{0.5cm}{\Yboxdim27pt\young({{\color{red}{4}}}{{\color{red}{5}}}{{\underline{\color{blue}{4}}}}~,~{{\color{red}{3}}}{{\underline{\color{blue}{1}}}}~,~{{\color{red}{1}}}{{\color{red}{2}}}{{\underline{\color{blue}{2}}}})}$
        \hspace{7em}
        \begin{tikzpicture}
            \node at (0,0) (bottom) {$\bullet$};
            \node [above left of=bottom] (r11) {$\bullet$};
            \node [above right of=bottom] (r12) {$\color{red}{1}$};
            \node [above left of=r11] (r21) {$\color{red}{4}$};
            \node [above right of=r11] (r22) {$\color{red}{3}$};
            \node [above right of=r12] (r23) {$\color{red}{2}$};
            \node [above right of=r21] (r31) {$\color{red}{5}$};
            \node [above right of=r22] (r32) {$\underline{\color{blue}{1}}$};
            \node [above right of=r23] (r33) {$\underline{\color{blue}{2}}$};
            \node [above right of=r31] (r41) {$\underline{\color{blue}{3}}$};
            \node [above right of=r32] (r42) {$\bullet$};
            \node [above right of=r41] (top) {$\bullet$};

            \draw (bottom) -- (r11) -- (r21) -- (r31) -- (r41) -- (top);
            \draw (r11) -- (r22) -- (r31);
            \draw (bottom) -- (r12) -- (r22) -- (r32) -- (r41);
            \draw (r12) -- (r23) -- (r32) -- (r42) -- (top);
            \draw (r23) -- (r33) -- (r42);
        \end{tikzpicture}
    \end{center}
    \caption{A pair $S,T$ of labelings on skew shapes such that $T$ extends $S$ in a type A poset, and their associated poset labelings at right.}
\end{figure}

\begin{definition}
    Suppose $S\sqcup T$ is a perforated pair on a skew shape such that the shape of each of $S,T$ are skew as well and $T$ extends $S$.  The \textbf{switch} of $S$ and $T$ is the perforated pair $T'\sqcup S'$ (where $S'$ extends $T'$) on the same skew shape formed by the \textbf{switching procedure}: switch adjacent pairs of elements of $S$ and $T$ in any manner until it is no longer possible to do so.
\end{definition}

We will show that the switch is well-defined independent of the choices of switches at each step.

\begin{example}  We switch the red tableau with the blue (which is also underlined).
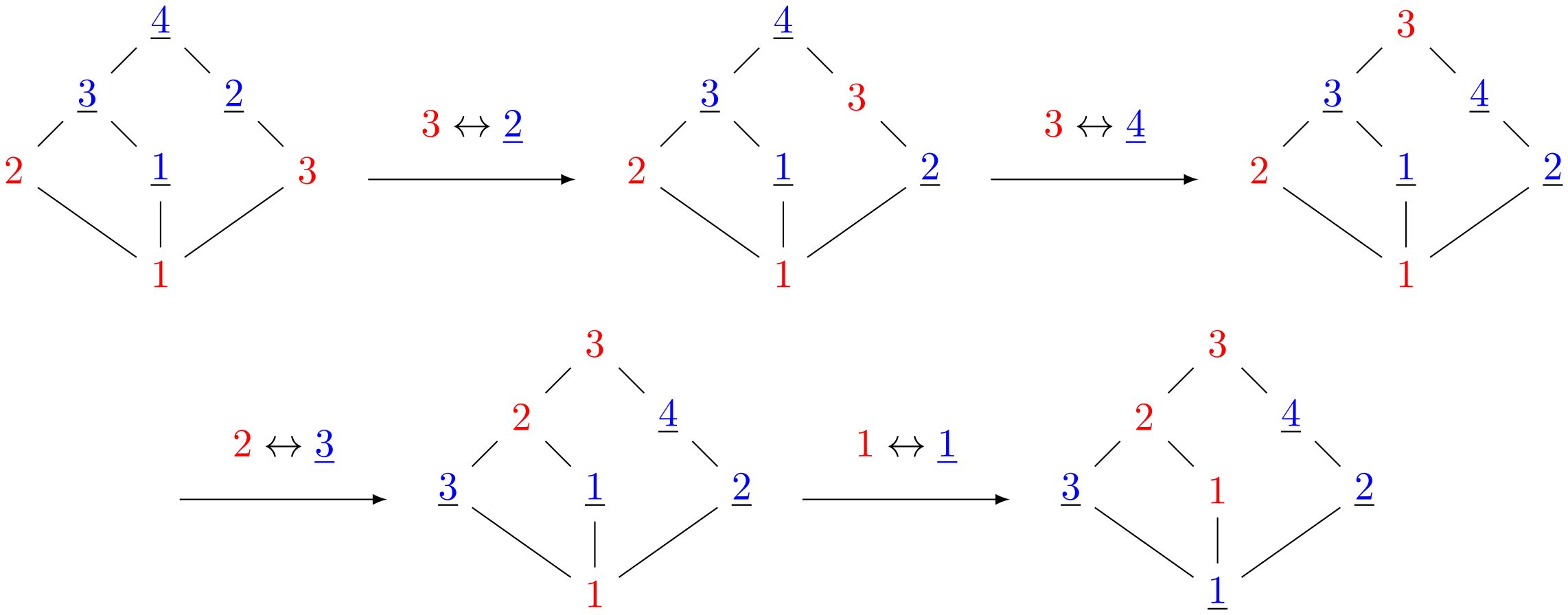
\begin{center}
    \begin{tikzpicture}
        \node (four two) at (0,0) {\underline{$\color{blue}{4}$}};
        \node [below left of=four two] (three two) {\underline{$\color{blue}{3}$}};
        \node [below right of=four two] (two two) {\underline{$\color{blue}{2}$}};
        \node [below right of=three two] (one two) {\underline{$\color{blue}{1}$}};
        \node [below left of=three two] (two one) {$\color{red}{2}$};
        \node [below right of=two two] (three one) {$\color{red}{3}$};
        \node [below of=one two] (one one) {$\color{red}{1}$};
        \draw (four two) -- (three two) -- (two one) -- (one one);
        \draw (three two) -- (one two) -- (one one);
        \draw (four two) -- (two two) -- (three one) -- (one one);

        \node at (3,-1) {$\color{red}{3} \color{black}\leftrightarrow\underline{\color{blue}{2}}$};
        \draw[-{latex}] (2,-1.5) -- ++(2,0);

        \node (four two) at (6,0) {\underline{$\color{blue}{4}$}};
        \node [below left of=four two] (three two) {\underline{$\color{blue}{3}$}};
        \node [below right of=four two] (two two) {$\color{red}{3}$};
        \node [below right of=three two] (one two) {\underline{$\color{blue}{1}$}};
        \node [below left of=three two] (two one) {$\color{red}{2}$};
        \node [below right of=two two] (three one) {\underline{$\color{blue}{2}$}};
        \node [below of=one two] (one one) {$\color{red}{1}$};
        \draw (four two) -- (three two) -- (two one) -- (one one);
        \draw (three two) -- (one two) -- (one one);
        \draw (four two) -- (two two) -- (three one) -- (one one);

        \node at (9,-1) {$\color{red}{3} \color{black}\leftrightarrow\underline{\color{blue}{4}}$};
        \draw[-{latex}] (8,-1.5) -- ++(2,0);

        \node (four two) at (12,0) {$\color{red}{3}$};
        \node [below left of=four two] (three two) {\underline{$\color{blue}{3}$}};
        \node [below right of=four two] (two two) {\underline{$\color{blue}{4}$}};
        \node [below right of=three two] (one two) {\underline{$\color{blue}{1}$}};
        \node [below left of=three two] (two one) {$\color{red}{2}$};
        \node [below right of=two two] (three one) {\underline{$\color{blue}{2}$}};
        \node [below of=one two] (one one) {$\color{red}{1}$};
        \draw (four two) -- (three two) -- (two one) -- (one one);
        \draw (three two) -- (one two) -- (one one);
        \draw (four two) -- (two two) -- (three one) -- (one one);
    \end{tikzpicture}
\end{center}

\begin{center}
    \begin{tikzpicture}
        \node at (-3,-1) {$\color{red}{2} \color{black}\leftrightarrow\underline{\color{blue}{3}}$};
        \draw[-{latex}] (-4,-1.5) -- ++(2,0);
        
        \node (four two) at (0,0) {$\color{red}{3}$};
        \node [below left of=four two] (three two) {$\color{red}{2}$};
        \node [below right of=four two] (two two) {\underline{$\color{blue}{4}$}};
        \node [below right of=three two] (one two) {\underline{$\color{blue}{1}$}};
        \node [below left of=three two] (two one) {\underline{$\color{blue}{3}$}};
        \node [below right of=two two] (three one) {\underline{$\color{blue}{2}$}};
        \node [below of=one two] (one one) {$\color{red}{1}$};
        \draw (four two) -- (three two) -- (two one) -- (one one);
        \draw (three two) -- (one two) -- (one one);
        \draw (four two) -- (two two) -- (three one) -- (one one);

        \node at (3,-1) {$\color{red}{1} \color{black}\leftrightarrow\underline{\color{blue}{1}}$};
        \draw[-{latex}] (2,-1.5) -- ++(2,0);

        \node (four two) at (6,0) {$\color{red}{3}$};
        \node [below left of=four two] (three two) {$\color{red}{2}$};
        \node [below right of=four two] (two two) {\underline{$\color{blue}{4}$}};
        \node [below right of=three two] (one two) {$\color{red}{1}$};
        \node [below left of=three two] (two one) {\underline{$\color{blue}{3}$}};
        \node [below right of=two two] (three one) {\underline{$\color{blue}{2}$}};
        \node [below of=one two] (one one) {\underline{$\color{blue}{1}$}};
        \draw (four two) -- (three two) -- (two one) -- (one one);
        \draw (three two) -- (one two) -- (one one);
        \draw (four two) -- (two two) -- (three one) -- (one one);
    \end{tikzpicture}
\end{center}
\end{example}

\begin{example}An alternate series of switches produces the same output.
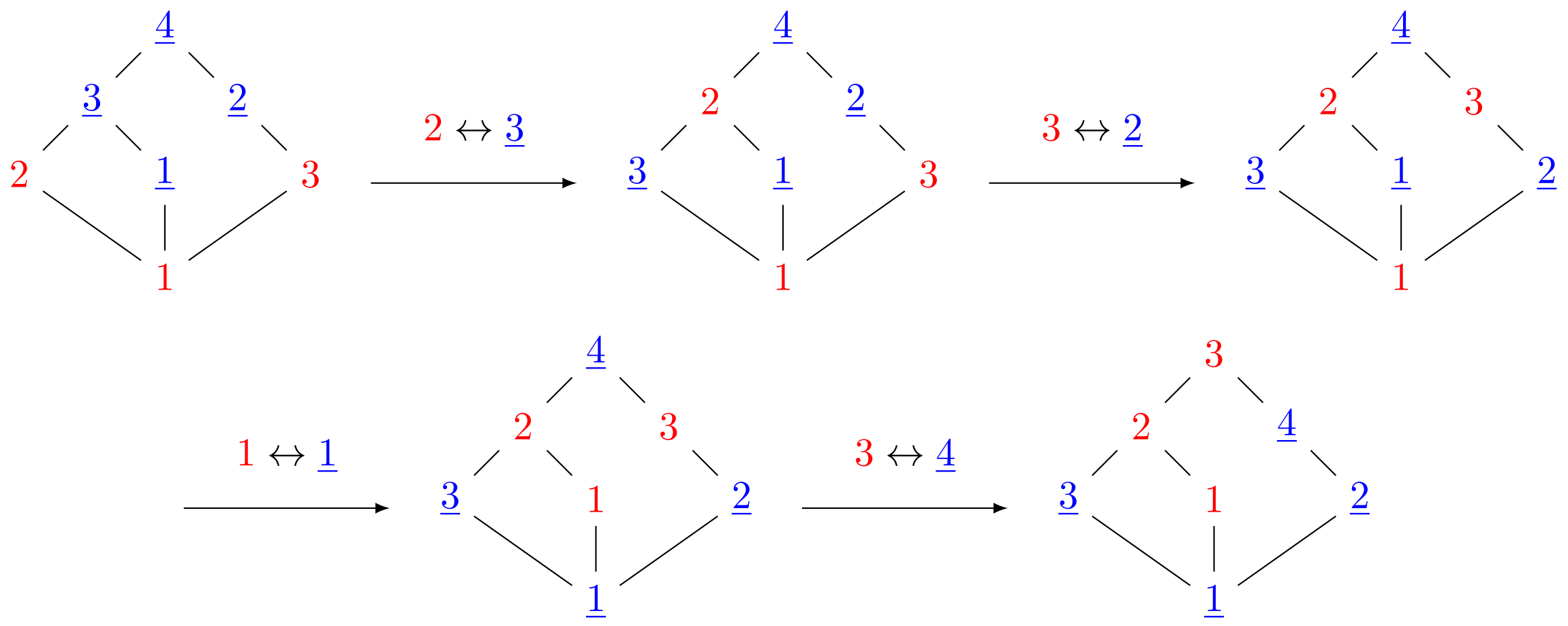
\begin{center}
    \begin{tikzpicture}
        \node (four two) at (0,0) {$\underline{\color{blue}{4}}$};
        \node [below left of=four two] (three two) {$\underline{\color{blue}{3}}$};
        \node [below right of=four two] (two two) {$\underline{\color{blue}{2}}$};
        \node [below right of=three two] (one two) {$\underline{\color{blue}{1}}$};
        \node [below left of=three two] (two one) {$\color{red}{2}$};
        \node [below right of=two two] (three one) {$\color{red}{3}$};
        \node [below of=one two] (one one) {$\color{red}{1}$};
        \draw (four two) -- (three two) -- (two one) -- (one one);
        \draw (three two) -- (one two) -- (one one);
        \draw (four two) -- (two two) -- (three one) -- (one one);

        \node at (3,-1) {$\color{red}{2} \color{black}\leftrightarrow\underline{\color{blue}{3}}$};
        \draw[-{latex}] (2,-1.5) -- ++(2,0);

        \node (four two) at (6,0) {$\underline{\color{blue}{4}}$};
        \node [below left of=four two] (three two) {$\color{red}{2}$};
        \node [below right of=four two] (two two) {$\underline{\color{blue}{2}}$};
        \node [below right of=three two] (one two) {$\underline{\color{blue}{1}}$};
        \node [below left of=three two] (two one) {$\underline{\color{blue}{3}}$};
        \node [below right of=two two] (three one) {$\color{red}{3}$};
        \node [below of=one two] (one one) {$\color{red}{1}$};
        \draw (four two) -- (three two) -- (two one) -- (one one);
        \draw (three two) -- (one two) -- (one one);
        \draw (four two) -- (two two) -- (three one) -- (one one);

        \node at (9,-1) {$\color{red}{3} \color{black}\leftrightarrow\underline{\color{blue}{2}}$};
        \draw[-{latex}] (8,-1.5) -- ++(2,0);

        \node (four two) at (12,0) {$\underline{\color{blue}{4}}$};
        \node [below left of=four two] (three two) {$\color{red}{2}$};
        \node [below right of=four two] (two two) {$\color{red}{3}$};
        \node [below right of=three two] (one two) {$\underline{\color{blue}{1}}$};
        \node [below left of=three two] (two one) {$\underline{\color{blue}{3}}$};
        \node [below right of=two two] (three one) {$\underline{\color{blue}{2}}$};
        \node [below of=one two] (one one) {$\color{red}{1}$};
        \draw (four two) -- (three two) -- (two one) -- (one one);
        \draw (three two) -- (one two) -- (one one);
        \draw (four two) -- (two two) -- (three one) -- (one one);
    \end{tikzpicture}
\end{center}

\begin{center}
    \begin{tikzpicture}
        \node at (-3,-1) {$\color{red}{1} \color{black}\leftrightarrow\underline{\color{blue}{1}}$};
        \draw[-{latex}] (-4,-1.5) -- ++(2,0);
        
        \node (four two) at (0,0) {$\underline{\color{blue}{4}}$};
        \node [below left of=four two] (three two) {$\color{red}{2}$};
        \node [below right of=four two] (two two) {$\color{red}{3}$};
        \node [below right of=three two] (one two) {$\color{red}{1}$};
        \node [below left of=three two] (two one) {$\underline{\color{blue}{3}}$};
        \node [below right of=two two] (three one) {$\underline{\color{blue}{2}}$};
        \node [below of=one two] (one one) {$\underline{\color{blue}{1}}$};
        \draw (four two) -- (three two) -- (two one) -- (one one);
        \draw (three two) -- (one two) -- (one one);
        \draw (four two) -- (two two) -- (three one) -- (one one);

        \node at (3,-1) {$\color{red}{3} \color{black}\leftrightarrow\underline{\color{blue}{4}}$};
        \draw[-{latex}] (2,-1.5) -- ++(2,0);

        \node (four two) at (6,0) {$\color{red}{3}$};
        \node [below left of=four two] (three two) {$\color{red}{2}$};
        \node [below right of=four two] (two two) {$\underline{\color{blue}{4}}$};
        \node [below right of=three two] (one two) {$\color{red}{1}$};
        \node [below left of=three two] (two one) {$\underline{\color{blue}{3}}$};
        \node [below right of=two two] (three one) {$\underline{\color{blue}{2}}$};
        \node [below of=one two] (one one) {$\underline{\color{blue}{1}}$};
        \draw (four two) -- (three two) -- (two one) -- (one one);
        \draw (three two) -- (one two) -- (one one);
        \draw (four two) -- (two two) -- (three one) -- (one one);
    \end{tikzpicture}
\end{center}
\end{example}

\begin{theorem}
    Assume the switching procedure transforms a labeling $S$ into $S_T$ and a labeling $T$ into $T_S$. Then $S_T$ and $T_S$ are independent of the particular sequence of switches performed to produce them.
\end{theorem}

\begin{proof}
    Assume $S$ has integer labels $s=1,\ldots,m$ and $T$ has integer labels $t=1,\ldots,n$. We will induct on $t-s$ to show:
    \begin{enumerate}
        \item If $s\leftrightarrow t$ is a switch in one sequence, then it must be a switch in the other.
        \item When $s\leftrightarrow t$ occurs in both sequences, the nodes that $s$ and $t$ occupy immediately before the switch (and thus immediately after) must be the same in both sequences, i.e., $s\leftrightarrow t$ cannot happen in different locations of $P\sqcup Q$ in the two sequences.
    \end{enumerate}
    Because $s$'s move up during the process and $t$'s move down, each $s$ must switch with an increasing sequence of $t$'s, and each $t$ must switch with a decreasing sequence of $s$'s. We will begin our induction by looking at $t-s<1-m$. In this case, there are no switches, so both of our hypotheses hold vacuously. 

    Now assume both hypotheses hold for $t-s<k$, and let $t-s=k$. Assume $s \leftrightarrow t$ occurs in the first sequences of switches and that, right before the switch, $s$ is at node $b$ and $t$ is at node $c$. We would like to show that this is also true for the second sequence, so we will first establish that $s$ must occupy $b$ at some point in the second sequence. 
    
    If $s$ is at $b$ in $\lambda\sqcup \mu$, this is obviously true, so we will suppose instead that the first sequence contains some switch $s\leftrightarrow t'$ that moves $s$ onto $b$. By necessity, $t'<t$, so by our first induction hypothesis, $s\leftrightarrow t'$ must happen in the second sequence as well. Thus, $s$ must occupy $b$ in the second sequence. Similarly, in the second sequence, $t$ must occupy $c$ at some point.

    At some point in the second sequence, a switch most move $s$ from $b$ or $t$ from $c$ since $b<c$, otherwise $S$ and $T$ would not be fully switched. We will suppose $t$ is the first to move and that $s''\leftrightarrow t$. 

    If $s''>s$, then $t-s''<t-s=k$, so our first hypothesis implies that $s''\leftrightarrow s$ also occurs in the first sequence, but this is a contradiction since $s\leftrightarrow t$ is the switch in the first sequence that moves $t$ from $c$, so $s''<s$. However, $s''\leftrightarrow t$ puts $s''$ at $c$, and $c$ is above the node labeled with $s$. Since switching must produce perforated pairs of labelings, $s''>s$. Thus, $s''=s$.
\end{proof}

\begin{theorem}
    The switching procedure is an involution.
\end{theorem}

\begin{proof}
    Consider the switching procedure applied to the labelings $S$ and $T$ on $P\sqcup Q$, and suppose some series of switches results in $S_T$ and $T_S$. When we reverse this sequence of switches, we return to $S$ and $T$. Since the outputs of the switching algorithm are independent of the sequence of switches, this process applies for every possible sequence of switches, and it must be an involution. 
\end{proof}

\begin{remark}
    We may think of switching $S,T$ as either sliding the entries of $T$ into those of $S$ starting from the largest entries of $S$, or as sliding the entries of $S$ into those of $T$ starting from the smallest entry of $T$.
\end{remark}

\subsection{Rectification, jeu de taquin, and evacuation}

We now generalize jeu de taquin (JDT) rectification to posets as follows.  Suppose $S$ is a skew labeling in $P$ of shape $\lambda/\mu$, and $X$ is a labeling of $\mu$.  If $\switch(X,S)=(S',X')$ yields the same $S'$ for all possible labelings $X$, then we say that $S'$ is the \textbf{rectification} of $S$, and if every $S$ has a well-defined rectification, then we say \textbf{JDT is well-defined} on the poset.

Not every poset has well-defined JDT.  For instance, the poset in Example \ref{ex: coswitch} below does not have well-defined JDT.  

Due to the notion of the \textbf{plactic monoid} in type A, a monoid formed by the operation of concatenating two tableaux and rectifying via JDT, we use the root word \textit{plactic} to define an operator that commutes with JDT as \textit{coplactic}.

\begin{definition}
    An operation on skew labelings is \textbf{coplactic} if it commutes with any sequence of JDT slides.
\end{definition}

For example, we will define crystal operators below, which are known to be coplactic in type A.

\begin{definition}
   Let $P$ be a poset on which JDT is well-defined.  Two skew labelings $S,T$ (possibly of different shapes) are in the same \textbf{rectification class} if they have the same rectification. 
\end{definition}

On a poset in which JDT is well-defined, we can define the operation of \textbf{evacuation} as follows, following \cite{Stanley}.  It is a well known involution on straight shape labelings.

\begin{definition}
    Let $T$ be a labeling of a straight shape within $P$, with largest entry $n$. The \textbf{evacuation} of $T$ is computed as follows:
    \begin{itemize}
        \item Delete the unique label on the minimum of $P$; let $i$ be its value.
        \item Switch the remaining entries of $T$ with the empty node, then label the newly emptied node with $n-i+1$ as part of a new labeling, $S$.
        \item Repeat the above steps until each entry of $T$ has been replaced.
    \end{itemize}
\end{definition}

We will primarily be using evacuation in its classical context on type A tableaux.

\subsection{Dual equivalence and ballotness}

We now establish some basic facts about dual equivalence in arbitrary posets, generalizing some of the theorems in Haiman's original paper on dual equivalence in types A and B \cite{dual_equiv}, and also by Thomas and Yong, who worked out dual equivalence rules for all (co)minuscule Grassmannians (corresponding to the self dual $d$-complete posets) \cite{cominusculedualequivalence}.

The natural extension of the definition of dual equivalence to skew poset labelings is as follows.

\begin{definition}
    Let $S,T$ be two labelings of the same skew shape $\mu$ in a poset $P$.  Let $X$ denote a skew labeling either extending $\mu$ or extended by $\mu$.  If $\switch(S,X)=(X',S')$ and $\switch(T,X)=(X',T')$ where the $X'$ labelings agree (or possibly with all pairs reversed if $\mu$ extends $X$), we say $S,T$ \textbf{switch $X$ in the same way}.  If $S,T$ switch all tableaux $X$ in the same way, then we say $S,T$ are \textbf{dual equivalent} and write $S\sim T$.
\end{definition}

It is clear that dual equivalence is an equivalence relation on labelings of a given shape.  

The following is immediate from the definition and we omit the proof.

\begin{lemma}\label{lem:dual-equivalence}
    Dual equivalence is preserved under switching by a fixed tableau $X$.  In other words, if $S\sim T$ and $X$ extends $S,T$, then if switching $S,T$ past $X$ yields $S',T'$, then $S'\sim T'$.
\end{lemma}

We now consider dual equivalence classes on posets $P$ in which JDT is well-defined.  We first note that if $\lambda$ is a straight shape and $P$ has well-defined JDT, then all labelings of shape $\lambda$ are dual equivalent to one another.

\begin{definition}
    Let $P$ be a poset on which JDT is well-defined, and let $\lambda/\mu$ be a skew shape in $P$.  Let $\mathcal{T}_{\lambda/\mu}$ be the set of all labelings of shape $\lambda/\mu$.  A \textbf{shape class} in $\mathcal{T}_{\lambda/\mu}$ is an equivalence class of fillings whose rectification shape is a given straight shape $\nu$. 
\end{definition}

\begin{prop}\label{prop:JDT-dual}
Within each shape class, each JDT equivalence class meets each dual equivalence class in a unique $T\in \mathcal{T}_{\lambda/\mu}$.
\end{prop}

\begin{proof}
    Let $S,U\in \mathcal{T}_{\lambda/\mu}$ rectify to the same shape.  Suppose $S$ rectifies to $V$. We wish to construct a unique $T$ that also rectifies to $V$ that is dual equivalent to $U$.

    For the construction, let $Y$ be the set of vacated squares formed by rectifying $U$ in some order $X$ (in other words, if $X$ labels $\mu$, $\switch(X,U)=(Q,Y)$ where $Q$ is the rectification of $U$).  Define $T$ by $\switch(V,Y)=(X,T)$.  Then $T$ certainly rectifies to $V$.  It is dual equivalent to $U$ by Lemma \ref{lem:dual-equivalence} because $Q$ is dual equivalent to $V$ and $U,T$ are formed by switching $Q,P$ respectively past $Y$.  

    To see that $T$ is unique, suppose $T'$ is another such tableau.  Then $\switch(X,T')=(V,Y)$ because $T'$ rectifies to $V$ and is dual equivalent to $U$ (so it switches $X$ to $Y$).  But since switch is an involution, we have $\switch(V,Y)=(X,T')=(X,T)$ and so $T=T'$.
\end{proof}

Proposition \ref{prop:JDT-dual}, for Type A, leads to a bijection between dual equivalence classes for skew shape $\lambda/\mu$ in shape class $\nu$, and \textbf{Littlewood-Richardson tableaux} of content $\nu$, which are also called \textbf{highest weight} or \textbf{ballot} tableaux.  

\begin{definition}
    A word $w=w_1\ldots w_n$ is \textbf{ballot} if when read from right to left, at each point (in each suffix $w_j\ldots w_n$) we have read at least as many $i$'s as $i+1$'s for all $i$.  
    
    A skew tableau $T$ (a labeling in type A, now allowing repeated entries) is \textbf{semistandard} if it is weakly increasing across and strictly increasing up columns.  We say $T$ is \textbf{ballot} if its \textbf{reading word} is ballot, that is, the word formed by reading the rows from top to bottom.
\end{definition}

An example is shown in Figure \ref{fig:ballot}. 

\begin{figure}

$$\young(13,:23,::112,:::::11)\hspace{1cm}\young(33,22,11111)\hspace{1cm} \young(18,:69,::237,:::::45)\hspace{1cm}\young(89,67,12345)$$

    \caption{A type A ballot tableau, its rectification, its standardization, and the rectification of its standardization.}
    \label{fig:ballot}
\end{figure}

Another way of defining a ballot skew tableau with content $\nu$ (meaning it has $\nu_i$ copies of the letter $i$ for all $i$) is that it is a semistandard Young tableau whose rectification is the unique ballot tableau of straight shape $\nu$.  This unique tableau is filled with $1$s along the bottom row, $2$s in the next row, and so on.   If we \textbf{standardize} this tableau, meaning replace the numbers with $1,2,\ldots,n$ in a way that respects the order with ties broken in reading order, we obtain the tableau at right in Figure \ref{fig:ballot}.

Thus, the ballot tableaux with content $\nu$ and shape $\lambda/\mu$ are in correspondence with the skew labelings in $\mathcal{T}_{\lambda/\mu}$ with shape class $\nu$ and rectification tableau being the standardization of the highest weight tableau of shape $\nu$.  By Proposition \ref{prop:JDT-dual}, we thus have the following corollary, as also shown for instance in \cite{1box_a}.

\begin{corollary}
    The type A ballot tableaux are in bijective correspondence with the dual equivalence classes for a given skew shape and shape class.
\end{corollary}

Throughout, we will define a notion of a ballot tableau for each $d$-complete poset that we study, in such a way that we can extend the above corollary; the ballot tableaux defined here will be in bijective correspondence with the dual equivalence classes for a given $d$-complete poset (and fixed rectification shape).  

\subsection{Coswitching}

We now define the main operation considered in this paper, the notion of \textit{coswitching}, essentially the natural coplactic version of switching.  Though we will define it on arbitrary labelings, we will think of it as an operation on dual equivalence classes (or equivalently, an appropriate notion of a Littlewood-Richardson tableau for a given poset).

\begin{definition}
    Suppose $U,S,T$ are labelings of skew shapes in a poset $P$ such that $S$ extends $U$ and $T$ extends $S$.  The \textbf{coswitch of $S,T$ relative to $U$} is the operation defined as follows.  If $s_1$ always denotes the switch between the first two tableaux in the sequence of three, and $s_2$ always denotes the switch between the second and third, define the relative switch by the sequence of operations $s_1,s_2,s_1,s_2,s_1.$ 
\end{definition}

\begin{example}\label{ex: coswitch} We coswitch the red and blue tableaux relative to the black.  The blue is underlined and the black is primed for ease of black and white reading.
    
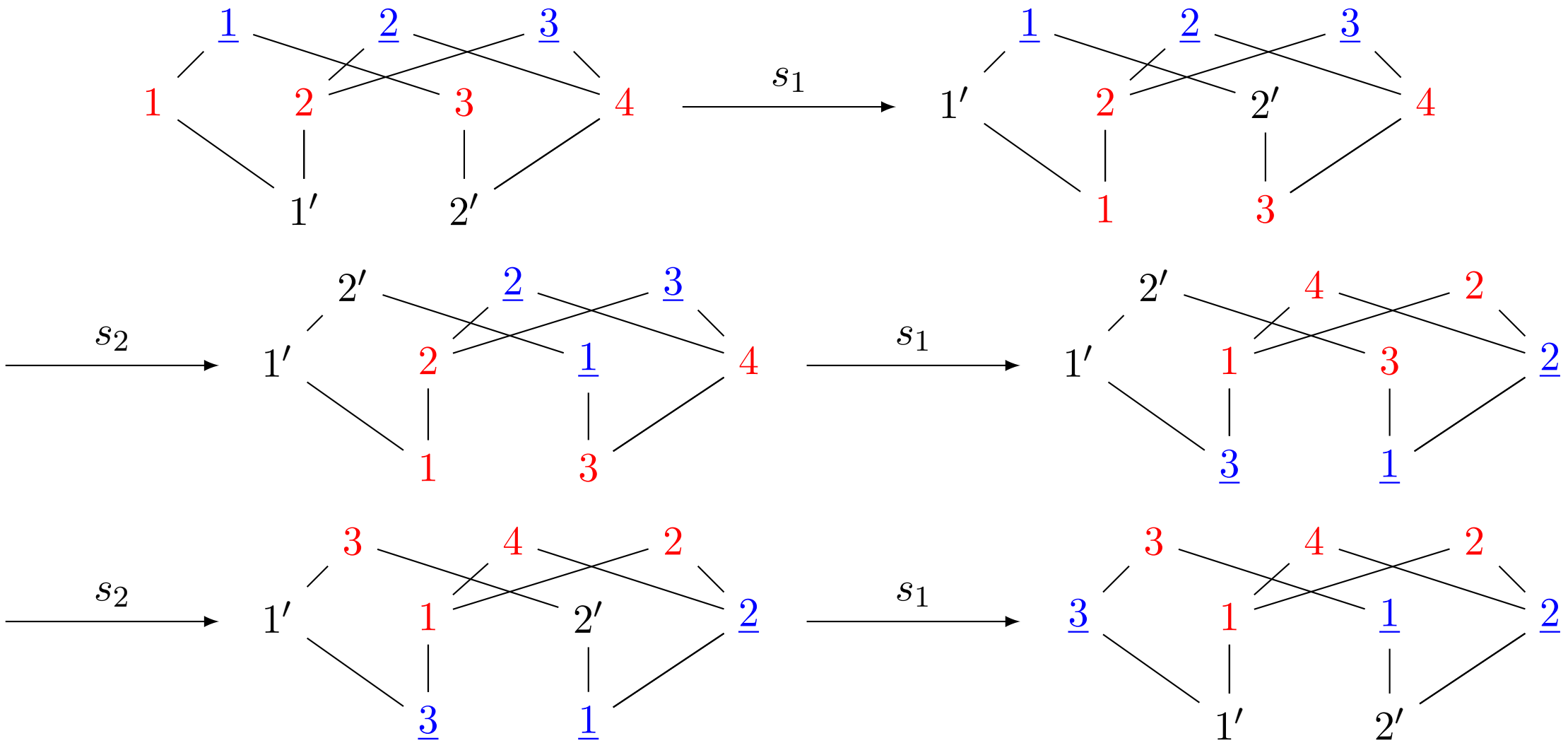
\begin{center}
        \begin{tikzpicture}
            \node (one three) at (0,0) {$\underline{\color{blue}{1}}$};
            \node (two three) at (1.5,0) {$\underline{\color{blue}{2}}$};
            \node (three three) at (3,0) {$\underline{\color{blue}{3}}$};
            \node [below left of=one three] (one two) {$\color{red}{1}$};
            \node [below right of=one three] (two two) {$\color{red}{2}$};
            \node [below right of=two three] (three two) {$\color{red}{3}$};
            \node [below right of=three three] (four two) {$\color{red}{4}$};
            \node [below of=two two] (one one) {$\color{black}{1'}$};
            \node [below of=three two] (two one) {$\color{black}{2'}$};
            \draw (one three) -- (one two) -- (one one);
            \draw (one three) -- (three two) -- (two one);
            \draw (two three) -- (two two) -- (one one);
            \draw (two three) -- (four two) -- (two one);
            \draw (three three) -- (two two) -- (one one);
            \draw (three three) -- (four two) -- (two one);

            \node at (5.25,-0.5) {$s_1$};
            \draw[-{latex}] (4.25,-.75) -- ++(2,0);

            \node (one three) at (7.5,0) {$\underline{\color{blue}{1}}$};
            \node (two three) at (9,0) {$\underline{\color{blue}{2}}$};
            \node (three three) at (10.5,0) {$\underline{\color{blue}{3}}$};
            \node [below left of=one three] (one two) {$\color{black}{1'}$};
            \node [below right of=one three] (two two) {$\color{red}{2}$};
            \node [below right of=two three] (three two) {$\color{black}{2'}$};
            \node [below right of=three three] (four two) {$\color{red}{4}$};
            \node [below of=two two] (one one) {$\color{red}{1}$};
            \node [below of=three two] (two one) {$\color{red}{3}$};
            \draw (one three) -- (one two) -- (one one);
            \draw (one three) -- (three two) -- (two one);
            \draw (two three) -- (two two) -- (one one);
            \draw (two three) -- (four two) -- (two one);
            \draw (three three) -- (two two) -- (one one);
            \draw (three three) -- (four two) -- (two one);
        \end{tikzpicture}
    \end{center}

    \begin{center}
        \begin{tikzpicture}
            \node at (-2.25,-0.5) {$s_2$};
            \draw[-{latex}] (-3.25,-0.75) -- ++(2,0);

            \node (one three) at (0,0) {$\color{black}{2'}$};
            \node (two three) at (1.5,0) {$\underline{\color{blue}{2}}$};
            \node (three three) at (3,0) {$\underline{\color{blue}{3}}$};
            \node [below left of=one three] (one two) {$\color{black}{1'}$};
            \node [below right of=one three] (two two) {$\color{red}{2}$};
            \node [below right of=two three] (three two) {$\underline{\color{blue}{1}}$};
            \node [below right of=three three] (four two) {$\color{red}{4}$};
            \node [below of=two two] (one one) {$\color{red}{1}$};
            \node [below of=three two] (two one) {$\color{red}{3}$};
            \draw (one three) -- (one two) -- (one one);
            \draw (one three) -- (three two) -- (two one);
            \draw (two three) -- (two two) -- (one one);
            \draw (two three) -- (four two) -- (two one);
            \draw (three three) -- (two two) -- (one one);
            \draw (three three) -- (four two) -- (two one); 

            \node at (5.25,-0.5) {$s_1$};
            \draw[-{latex}] (4.25,-0.75) -- ++(2,0);

            \node (one three) at (7.5,0) {$\color{black}{2'}$};
            \node (two three) at (9,0) {$\color{red}{4}$};
            \node (three three) at (10.5,0) {$\color{red}{2}$};
            \node [below left of=one three] (one two) {$\color{black}{1'}$};
            \node [below right of=one three] (two two) {$\color{red}{1}$};
            \node [below right of=two three] (three two) {$\color{red}{3}$};
            \node [below right of=three three] (four two) {$\underline{\color{blue}{2}}$};
            \node [below of=two two] (one one) {$\underline{\color{blue}{3}}$};
            \node [below of=three two] (two one) {$\underline{\color{blue}{1}}$};
            \draw (one three) -- (one two) -- (one one);
            \draw (one three) -- (three two) -- (two one);
            \draw (two three) -- (two two) -- (one one);
            \draw (two three) -- (four two) -- (two one);
            \draw (three three) -- (two two) -- (one one);
            \draw (three three) -- (four two) -- (two one); 
        \end{tikzpicture}
    \end{center}

    \begin{center}
        \begin{tikzpicture}
            \node at (-2.25,-0.5) {$s_2$};
            \draw[-{latex}] (-3.25,-0.75) -- ++(2,0);

            \node (one three) at (0,0) {$\color{red}{3}$};
            \node (two three) at (1.5,0) {$\color{red}{4}$};
            \node (three three) at (3,0) {$\color{red}{2}$};
            \node [below left of=one three] (one two) {$\color{black}{1'}$};
            \node [below right of=one three] (two two) {$\color{red}{1}$};
            \node [below right of=two three] (three two) {$\color{black}{2'}$};
            \node [below right of=three three] (four two) {$\underline{\color{blue}{2}}$};
            \node [below of=two two] (one one) {$\underline{\color{blue}{3}}$};
            \node [below of=three two] (two one) {$\underline{\color{blue}{1}}$};
            \draw (one three) -- (one two) -- (one one);
            \draw (one three) -- (three two) -- (two one);
            \draw (two three) -- (two two) -- (one one);
            \draw (two three) -- (four two) -- (two one);
            \draw (three three) -- (two two) -- (one one);
            \draw (three three) -- (four two) -- (two one); 

            \node at (5.25,-0.5) {$s_1$};
            \draw[-{latex}] (4.25,-0.75) -- ++(2,0);

            \node (one three) at (7.5,0) {$\color{red}{3}$};
            \node (two three) at (9,0) {$\color{red}{4}$};
            \node (three three) at (10.5,0) {$\color{red}{2}$};
            \node [below left of=one three] (one two) {$\underline{\color{blue}{3}}$};
            \node [below right of=one three] (two two) {$\color{red}{1}$};
            \node [below right of=two three] (three two) {$\underline{\color{blue}{1}}$};
            \node [below right of=three three] (four two) {$\underline{\color{blue}{2}}$};
            \node [below of=two two] (one one) {$\color{black}{1'}$};
            \node [below of=three two] (two one) {$\color{black}{2'}$};
            \draw (one three) -- (one two) -- (one one);
            \draw (one three) -- (three two) -- (two one);
            \draw (two three) -- (two two) -- (one one);
            \draw (two three) -- (four two) -- (two one);
            \draw (three three) -- (two two) -- (one one);
            \draw (three three) -- (four two) -- (two one);
        \end{tikzpicture}
    \end{center}

If the $1'$ and $2'$ are swapped, we get a different relative coswitch output for the red and blue tableaux.  
\end{example}

\begin{definition}
In a poset $P$ in which JDT is well-defined, suppose $T$ extends $S$.  Then the \textbf{coswitch} of $S$ and $T$ is the output $(T',S')$ of coswitching with \textit{any} labeling $U$ of the inner shape of $S$ (which will all give equivalent results).
\end{definition}

\begin{remark}
    We note that coswitching preserves both dual equivalence classes and rectification by Lemma \ref{lem:dual-equivalence}.  We therefore will think of it as an operation on dual equivalence classes, and use a notion of ballot tableau for each $d$-complete poset to represent each class.
\end{remark}

In the setting in which JDT is well-defined, since the choice of $U$ does not matter, we can think of coswitching $S,T$ as being the output of the following algorithm.

\begin{algorithm}  If $P$ has well-defined JDT, we may compute $\coswitch_P(S,T)$ as follows.
    \begin{itemize}
    \item \textbf{Rectify:} Think of all the elements of $S$ as less than all the elements of $T$ and consider $S\sqcup T$ as a single tableau.  Rectify this tableau using JDT, forming a straight shape tableau $\widetilde{S}\sqcup \widetilde{T}$, and keep track of the order in which boxes were vacated using \textbf{tracking labels} (which are essentially the elements of $U$).
    \item \textbf{Switch:} Switch the rectified elements of $\widetilde{S}$ with those of $\widetilde{T}$ in the rectified picture, forming  a pair $\widetilde{T}',\widetilde{S}'$.
    \item \textbf{Unrectify:} Using the tracking labels in reverse order from the ordering in which they were vacated, perform outer slides on $\widetilde{T}'\sqcup \widetilde{S}'$ to form $T',S'$, which is the coswitch of $S,T$.
\end{itemize}
\end{algorithm}

In what follows, when we coswitch $S,T$, we will often use letters with subscripts like $x_1,x_2,\ldots$ to denote the entries of $S$, to easily distinguish them from the numbers $1,2,\ldots$ in $T$.

\subsection{Type A coswitching}

We now recall the type A version of coswitching \cite{bigpaper}, which gives a local algorithm for coswitching that does not require rectification.  We recall that \textbf{crystals} in type A are defined via a weight raising and weight lowering coplactic operators, $E_i$ and $F_i$ respectively, that act on both semistandard Young tableaux and their reading words. 

\begin{definition}
Let $w$ be a word. Then the crystal operators $E_i(w)$ and $F_i(w)$ can be computed as follows. Consider the $i,i+1$-subword of $w$ with each $i$ and $i+1$ replaced with a ) and ( respectively. Starting from the end of the subword, pair off each ( with the closest unpaired ) to the right if it exists. If there is an unmatched (, then $E_i(w)$ changes the first unmatched ( to a ), otherwise $E_i(w)=\emptyset$. Similarly, $F_i(w)$ will instead change the last unmatched ) to a ( if it exists, otherwise $F_i(w)=\emptyset$.
\end{definition}

We now can recall the simplest local type A algorithm, which involves a mix of swapping steps and applications of crystal operators. A modification of this algorithm for type B tableaux can be found in \cite{bigpaper}.  We first recall from \cite{bigpaper} that the coplactic evacuation of a skew tableau $Y$ (meaning, the operation of rectifying, evacuating, and unrectifying) can be computed using Phase 1a, Phase 1b, and Phase 2 in Definition \ref{def:typeA} below where we assume the $T$ tableau is empty.

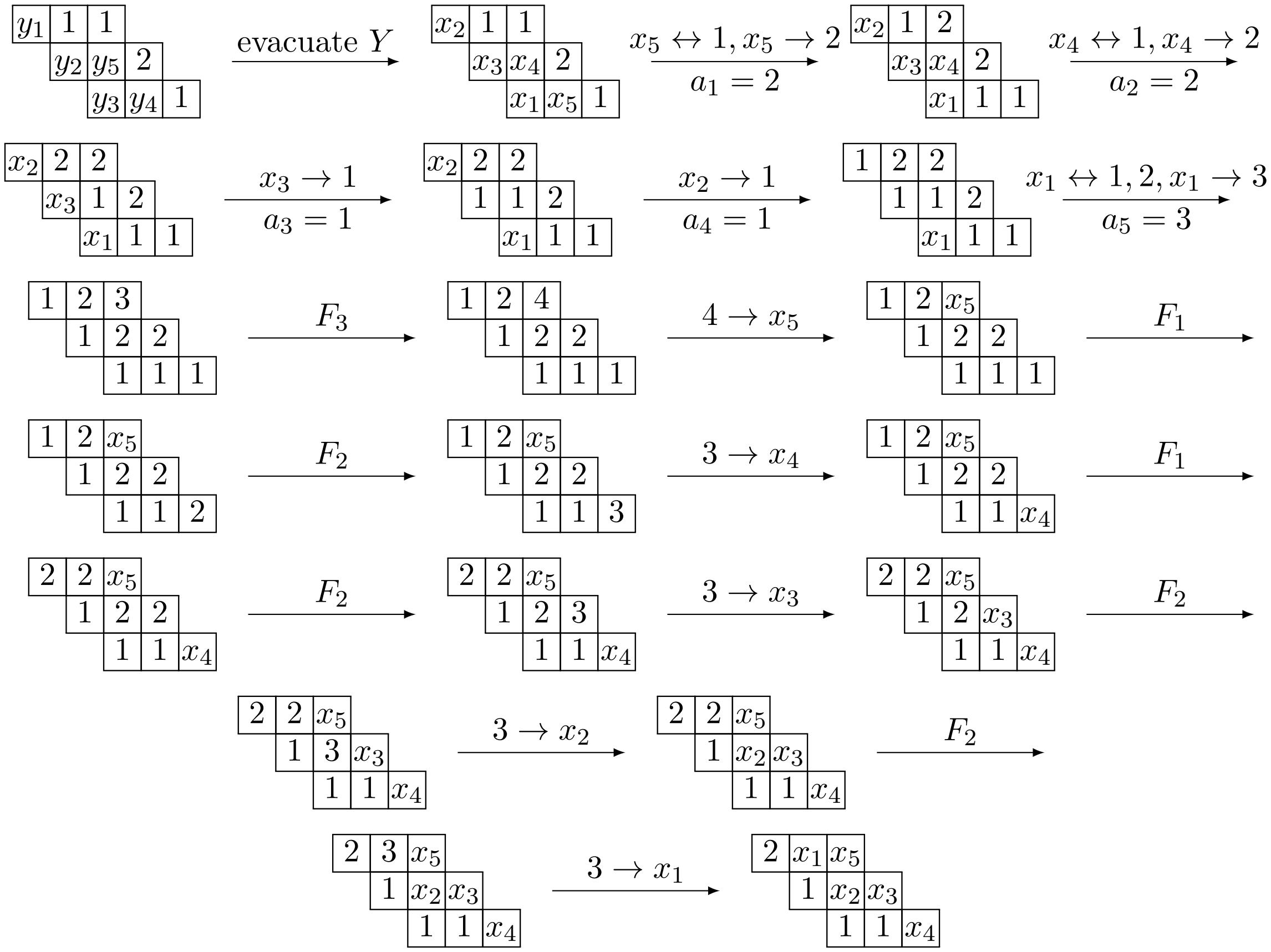
\begin{figure}
        \begin{center}
        \begin{tikzpicture}
            \node at (0,0) {$\begin{ytableau}
                y_1 & 1 & 1 \\
                \none & y_2 & y_5 & 2 \\
                \none & \none & y_3 & y_4 & 1
            \end{ytableau}$};
            \draw[-{latex}] (1.5,0) -- ++(2,0);
            \node at (2.5,0.25) {evacuate $Y$};
            \node at (5,0) {$\begin{ytableau}
                x_2 & 1 & 1 \\
                \none & x_3 & x_4 & 2 \\
                \none & \none & x_1 & x_5 & 1
            \end{ytableau}$};
            \draw[-{latex}] (6.5,0) -- ++(2,0);
            \node at (7.5,0.25) {$x_5\leftrightarrow1,x_5\rightarrow2$};
            \node at (7.5,-0.25) {$a_1=2$};
            \node at (10,0) {$\begin{ytableau}
                x_2 & 1 & 2 \\
                \none & x_3 & x_4 & 2 \\
                \none & \none & x_1 & 1 & 1
            \end{ytableau}$};
            \draw[-{latex}] (11.5,0) -- ++(2,0);
            \node at (12.5,0.25) {$x_4\leftrightarrow1,x_4\rightarrow2$};
            \node at (12.5,-0.25) {$a_2=2$};
        \end{tikzpicture}

        \begin{tikzpicture}
            \node at (0,0) {$\begin{ytableau}
                x_2 & 2 & 2 \\
                \none & x_3 & 1 & 2 \\
                \none & \none & x_1 & 1 & 1
            \end{ytableau}$};
            \draw[-{latex}] (1.5,0) -- ++(2,0);
            \node at (2.5,0.25) {$x_3\rightarrow1$};
            \node at (2.5,-0.25) {$a_3=1$};
            \node at (5,0) {$\begin{ytableau}
                x_2 & 2 & 2 \\
                \none & 1 & 1 & 2 \\
                \none & \none & x_1 & 1 & 1
            \end{ytableau}$};
            \draw[-{latex}] (6.5,0) -- ++(2,0);
            \node at (7.5,0.25) {$x_2\rightarrow 1$};
            \node at (7.5,-0.25) {$a_4=1$};
            \node at (10,0) {$\begin{ytableau}
                1 & 2 & 2 \\
                \none & 1 & 1 & 2 \\
                \none & \none & x_1 & 1 & 1
            \end{ytableau}$};
            \draw[-{latex}] (11.5,0) -- ++(2,0);
            \node at (12.5,0.25) {$x_1\leftrightarrow1,2,x_1\rightarrow 3$};
            \node at (12.5,-0.25) {$a_5=3$};
        \end{tikzpicture}

        \begin{tikzpicture}
            \node at (0,0) {$\begin{ytableau}
                1 & 2 & 3 \\
                \none & 1 & 2 & 2 \\
                \none & \none & 1 & 1 & 1
            \end{ytableau}$};
            \draw[-{latex}] (1.5,0) -- ++(2,0);
            \node at (2.5,0.25) {$F_3$};
            \node at (5,0) {$\begin{ytableau}
                1 & 2 & 4 \\
                \none & 1 & 2 & 2 \\
                \none & \none & 1 & 1 & 1
            \end{ytableau}$};
            \draw[-{latex}] (6.5,0) -- ++(2,0);
            \node at (7.5,0.25) {$4\rightarrow x_5$};
            \node at (10,0) {$\begin{ytableau}
                1 & 2 & x_5 \\
                \none & 1 & 2 & 2 \\
                \none & \none & 1 & 1 & 1
            \end{ytableau}$};
            \draw[-{latex}] (11.5,0) -- ++(2,0);
            \node at (12.5,0.25) {$F_1$};
        \end{tikzpicture}

        \begin{tikzpicture}
            \node at (0,0) {$\begin{ytableau}
                1 & 2 & x_5 \\
                \none & 1 & 2 & 2 \\
                \none & \none & 1 & 1 & 2
            \end{ytableau}$};
            \draw[-{latex}] (1.5,0) -- ++(2,0);
            \node at (2.5,0.25) {$F_2$};
            \node at (5,0) {$\begin{ytableau}
                1 & 2 & x_5 \\
                \none & 1 & 2 & 2 \\
                \none & \none & 1 & 1 & 3
            \end{ytableau}$};
            \draw[-{latex}] (6.5,0) -- ++(2,0);
            \node at (7.5,0.25) {$3\rightarrow x_4$};
            \node at (10,0) {$\begin{ytableau}
                1 & 2 & x_5 \\
                \none & 1 & 2 & 2 \\
                \none & \none & 1 & 1 & x_4
            \end{ytableau}$};
            \draw[-{latex}] (11.5,0) -- ++(2,0);
            \node at (12.5,0.25) {$F_1$};
        \end{tikzpicture}

        \begin{tikzpicture}
            \node at (0,0) {$\begin{ytableau}
                2 & 2 & x_5 \\
                \none & 1 & 2 & 2 \\
                \none & \none & 1 & 1 & x_4
            \end{ytableau}$};
            \draw[-{latex}] (1.5,0) -- ++(2,0);
            \node at (2.5,0.25) {$F_2$};
            \node at (5,0) {$\begin{ytableau}
                2 & 2 & x_5 \\
                \none & 1 & 2 & 3 \\
                \none & \none & 1 & 1 & x_4
            \end{ytableau}$};
            \draw[-{latex}] (6.5,0) -- ++(2,0);
            \node at (7.5,0.25) {$3\rightarrow x_3$};
            \node at (10,0) {$\begin{ytableau}
                2 & 2 & x_5 \\
                \none & 1 & 2 & x_3 \\
                \none & \none & 1 & 1 & x_4
            \end{ytableau}$};
            \draw[-{latex}] (11.5,0) -- ++(2,0);
            \node at (12.5,0.25) {$F_2$};
        \end{tikzpicture}

        \begin{tikzpicture}
            \node at (0,0) {$\begin{ytableau}
                2 & 2 & x_5 \\
                \none & 1 & 3 & x_3 \\
                \none & \none & 1 & 1 & x_4
            \end{ytableau}$};
            \draw[-{latex}] (1.5,0) -- ++(2,0);
            \node at (2.5,0.25) {$3\rightarrow x_2$};
            \node at (5,0) {$\begin{ytableau}
                2 & 2 & x_5 \\
                \none & 1 & x_2 & x_3 \\
                \none & \none & 1 & 1 & x_4
            \end{ytableau}$};
            \draw[-{latex}] (6.5,0) -- ++(2,0);
            \node at (7.5,0.25) {$F_2$};
        \end{tikzpicture}

        \begin{tikzpicture}
            \node at (0,0) {$\begin{ytableau}
                2 & 3 & x_5 \\
                \none & 1 & x_2 & x_3 \\
                \none & \none & 1 & 1 & x_4
            \end{ytableau}$};
            \draw[-{latex}] (1.5,0) -- ++(2,0);
            \node at (2.5,0.25) {$3\rightarrow x_1$};
            \node at (5,0) {$\begin{ytableau}
                2 & x_1 & x_5 \\
                \none & 1 & x_2 & x_3 \\
                \none & \none & 1 & 1 & x_4
            \end{ytableau}$};
        \end{tikzpicture}
    \end{center}

    \caption{The coswitching algorithm in type A from \cite{bigpaper}.}
    \label{fig:typeA-example}
\end{figure}

\begin{definition}\label{def:typeA}
    (Type A mixed algorithm) Let $Y$ be a standard Young tableau such that $|Y|=n$, and let $T$ be a ballot semistandard Young tableau that extends Y.   Then $\coswitch_\mathrm{A}(Y,T)=(T',X')$ can be computed as follows.     
    
    Set $i=n$ and $j=1$. Compute $\mathrm{evacuation}(Y)=X$ (via the three phases below where we treat the $T$ tableau as empty).  Then, apply the phases below to $(X,T)$:

    \begin{itemize}
        \item \textbf{Phase 1a:} If $x_i$ precedes all of the $j$s in reading order, replace $x_i$ by $j$, record $a_{n-i+1}=j$, and proceed to Phase 1b. If $x_i$ does not precede all of the $j$s in reading order, switch $x_i$ with the $j$ immediately preceding it in reading order. Increment $j$ and repeat Phase 1a.

        \item \textbf{Phase 1b:} If $i=1$, proceed to Phase 2. If $i\neq 1$, decrement $i$, reset $j=1$, and repeat Phase 1a.

        \item \textbf{Phase 2:} Apply $F_{a_{n-i+1}},F_{a_{n-i+1}+1},F_{a_{n-i+1}+2},\ldots,F_{n}$. Replace the new $n+1$ entry by $x_{n-i+1}$. Increment $i$ by one and repeat Phase 2.
    \end{itemize}
\end{definition}

An example is shown in Figure \ref{fig:typeA-example}.

\section{Trees} \label{sec:trees}

We now give a complete algorithm for coswitching on trees - that is, $d$-complete posets whose Hasse diagram is a rooted tree (with root $0$).  This will allow us to predict, in more general $d$-complete posets, which of the irreducibles each $x_i$ will land in.

Note that a rooted tree can be thought of as a slant sum of many singleton posets, and any rooted tree is $d$-complete.

\begin{definition}
    Let $P$ be a rooted tree poset and let $p\in P$.  We define the \textbf{$t$-level branch containing $p$} as follows: Consider the unique path from the root to $p$, say, $0=p_0,p_1,p_2,\ldots,p_m=p$.  Then the $t$-level branch is the principle upper order ideal generated by $p_t$.
\end{definition}

We now describe coswitching for $X$ being one box $x$, on a poset $P$.  We assume the skew tableau $T$ that extends $x$ is standard for the poset $P$, labeled with $1,2,\ldots,n$ in a way that respects the poset ordering.

\begin{lemma}\label{lem:tree-one-box}
    The coswitch of $x$ and $T$ can be computed via the following algorithm: set $t=0$ and $s=0$. 
    \begin{itemize}
        \item If there is an element $m$ in the $t$-level branch of $x$ greater than $s$, swap $x$ with the minimum such $m$, increment $t$, set $s=m$, and repeat this step.
        \item Otherwise, the algorithm terminates.
    \end{itemize}
\end{lemma}

\begin{proof}
    When we rectify $x\sqcup T$, the $x$ will end up at the root, and the root of the $1$-level branch containing $1$ will be labeled $1$.  This will swap with $x$, and if we unrectify at this point treating the $x$ as $1.5$, then the $x$ unrectifies to where $1$ started and the $1$ unrectifies to where $x$ started, or equivalently, they swapped places in the skew tableau.

    Now, again in the rectified picture, after swapping $x$ past $1$, it remains in that 1-level tree for the rest of its swaps and its unrectification.  The element above it in the rectified picture will be the smallest element in the branch larger than $1$, in the unrectified picture, and so $x$ swaps with this element in both pictures. 

    We inductively continue and the algorithm follows.
\end{proof}

\begin{figure}

\begin{center}
    \begin{tikzpicture}[sibling distance=25mm, level distance=8mm, level 2/.style={sibling distance=10mm}]
  \node[fill, circle, inner sep = 2pt] at (0,0) {} [grow'=up]
    child {[fill] circle (2pt)
      child {node {1}
        child {node {7}
          child {[fill] circle (2pt)}
          }
        }
      child {node {4}
        child {node {9}}
        child {node {8}
          child {[fill] circle (2pt)}}}
    }
    child {node {5}
      child {[fill] circle (2pt)
        child {[fill] circle (2pt)}
      }
      child {node {6}}
    }
    child {[fill] circle (2pt)
      child {[fill] circle (2pt)}
      child {node {$x$}
         child {node {3}}
         child {node {2}
           child {[fill] circle (2pt)}
           child {[fill] circle (2pt)}
         }
         }
    };
\end{tikzpicture}
\raisebox{2cm}{$\longrightarrow$}\hspace{0.5cm}
 \begin{tikzpicture}[sibling distance=25mm, level distance=8mm, level 2/.style={sibling distance=10mm}]
    \node[fill, circle, inner sep = 2pt] at (8.5,0) {} [grow'=up]
    child {[fill] circle (2pt)
      child {node {$x$}
        child {node {7}
          child {[fill] circle (2pt)}
          }
        }
      child {node {4}
        child {node {9}}
        child {node {8}
          child {[fill] circle (2pt)}}}
    }
    child {node {5}
      child {[fill] circle (2pt)
        child {[fill] circle (2pt)}
      }
      child {node {6}}
    }
    child {[fill] circle (2pt)
      child {[fill] circle (2pt)}
      child {node {1}
         child {node {3}}
         child {node {2}
           child {[fill] circle (2pt)}
           child {[fill] circle (2pt)}
         }
         }
    };
\end{tikzpicture}
\end{center}
\vspace{0.3cm}
\begin{center}
    \raisebox{2cm}{$\longrightarrow$}\hspace{0.2cm}
    \begin{tikzpicture}[sibling distance=22mm, level distance=8mm, level 2/.style={sibling distance=10mm}]
  \node[fill, circle, inner sep = 2pt] at (0,0) {} [grow'=up]
    child {[fill] circle (2pt)
      child {node {4}
        child {node {7}
          child {[fill] circle (2pt)}
          }
        }
      child {node {$x$}
        child {node {9}}
        child {node {8}
          child {[fill] circle (2pt)}}}
    }
    child {node {5}
      child {[fill] circle (2pt)
        child {[fill] circle (2pt)}
      }
      child {node {6}}
    }
    child {[fill] circle (2pt)
      child {[fill] circle (2pt)}
      child {node {1}
         child {node {3}}
         child {node {2}
           child {[fill] circle (2pt)}
           child {[fill] circle (2pt)}
         }
         }
    };
\end{tikzpicture}
\raisebox{2cm}{$\longrightarrow$}\hspace{0.5cm}
 \begin{tikzpicture}[sibling distance=22mm, level distance=8mm, level 2/.style={sibling distance=10mm}]
    \node[fill, circle, inner sep = 2pt] at (8.5,0) {} [grow'=up]
    child {[fill] circle (2pt)
      child {node {4}
        child {node {7}
          child {[fill] circle (2pt)}
          }
        }
      child {node {8}
        child {node {9}}
        child {node {$x$}
          child {[fill] circle (2pt)}}}
    }
    child {node {5}
      child {[fill] circle (2pt)
        child {[fill] circle (2pt)}
      }
      child {node {6}}
    }
    child {[fill] circle (2pt)
      child {[fill] circle (2pt)}
      child {node {1}
         child {node {3}}
         child {node {2}
           child {[fill] circle (2pt)}
           child {[fill] circle (2pt)}
         }
         }
    };
\end{tikzpicture}
\end{center}
\caption{An example of the coswitching algorithm on a tree.}
\label{fig:tree-example}
\end{figure}
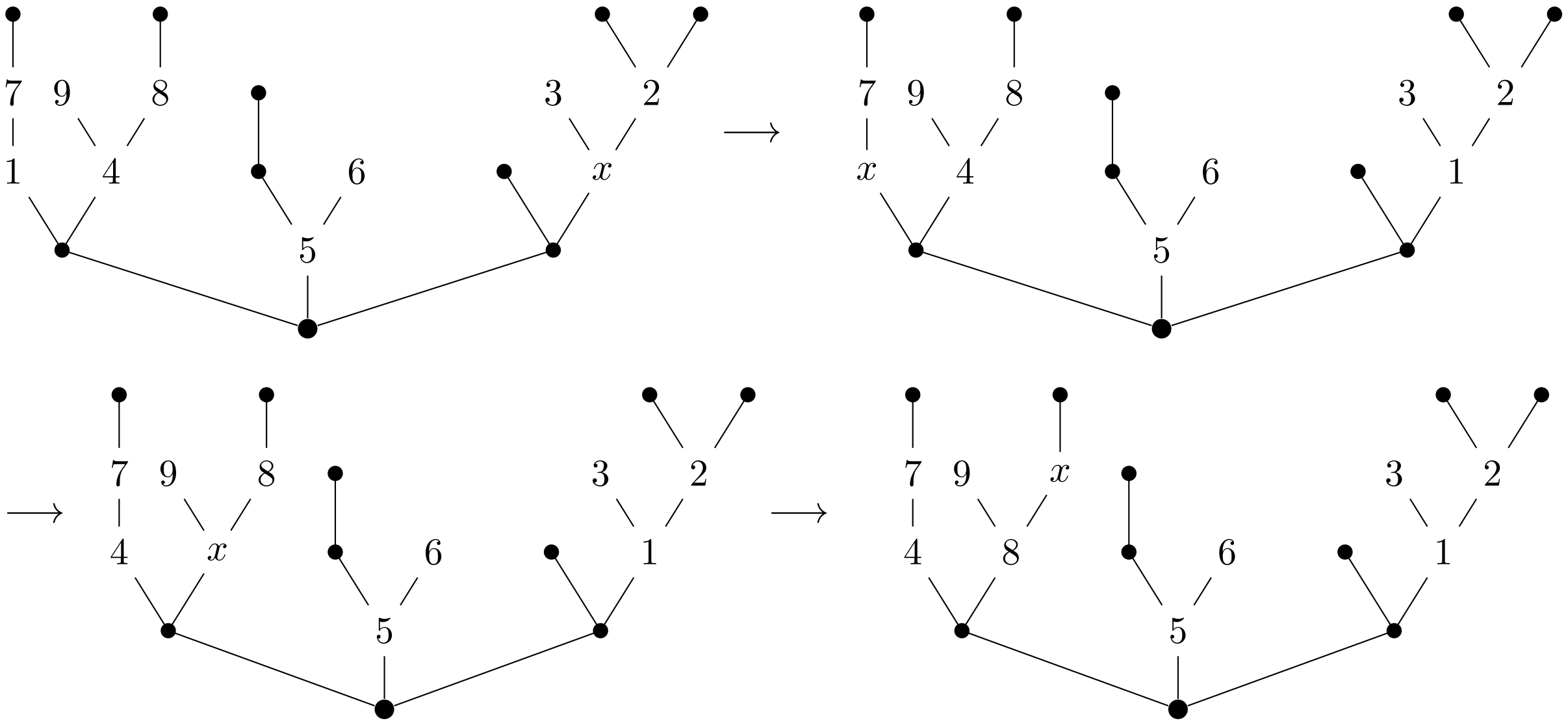

\begin{example}
    Starting with the diagram at left in the top row of Figure \ref{fig:tree-example}, we look for the smallest element in the $0$-level branch containing $x$, namely the entire tree, that is bigger than $0$.  That is $1$, so we swap $x$ with $1$ to obtain the tree at right in the top row. Now $t=1$ and $s=1$.  So we look at the 1-level branch of $x$, which is the left branch of the tree, and look for the smallest element greater than $1$ we can switch it with, which is $4$. We swap $x$ with $4$ as shown at left in the bottom row of Figure \ref{fig:tree-example}. Now $s=4$ and $t=2$, and the $2$-level branch is the branch rooted at $x$.  So we swap with $8$ to obtain the right tree in the bottom row.  Then, $x$ is alone in its $3$-level branch, and we are done.
\end{example}

We now generalize to the setting that $|X|>1$.

\begin{definition}
    Let $(X,T)$ be skew labelings that extend each other in a tree poset $P$.   The \textbf{ground tree} of each $x_i$ is determined as follows.  The ground tree of the minimum $x_1$ is all of $P$; delete the bottom node of this ground tree and the label $x_1$, and consider the remaining trees.  In a given 1-level tree $P'$, the ground tree of its minimum element $x_i$ with $i>1$ is $P'$.  Repeating this process assigns every element to a unique ground tree. 
\end{definition}

\begin{lemma}\label{lem:root}
   When we rectify $X$, each $x_i$ lands at the root of its ground tree.
\end{lemma}

\begin{proof}
    Clearly the root node of the tree will be occupied by $x_1$ in the rectification of $X$.  Then, each branch has a new root formed by a $1$-level tree, and the minimum element of $X$ remaining in that branch must rectify into the root, and so on.  This completes the proof.
\end{proof}

We now can state a full local algorithm for coswitching on trees.

\begin{theorem}
    To coswitch $(X,T)$ in a tree poset $P$, first coswitch $x_n$ in its ground tree using the one box algorithm, then coswitch $x_{n-1}$ in its ground tree, and so on until we have coswitched $x_1$ past the tableau as well.
\end{theorem}

\begin{proof}
    This algorithm precisely matches the switching algorithm when $X\sqcup T$ is a straight shape (rectified) labeling.  If we rectify, switch $x_n$ past $T$, and then unrectify the result, then by Lemma \ref{lem:tree-one-box}, this is equivalent to coswitching $x_n$ within its ground tree, since by Lemma \ref{lem:root} it is at the root of the ground tree in the rectification.  We then rectify again and switch $x_{n-1}$ past the tree and so on, and a similar argument for $x_{n-1},\ldots,x_1$ completes the proof.
\end{proof}

\section{Type A\texorpdfstring{$^{k+}$}{}} \label{sec:akplus}

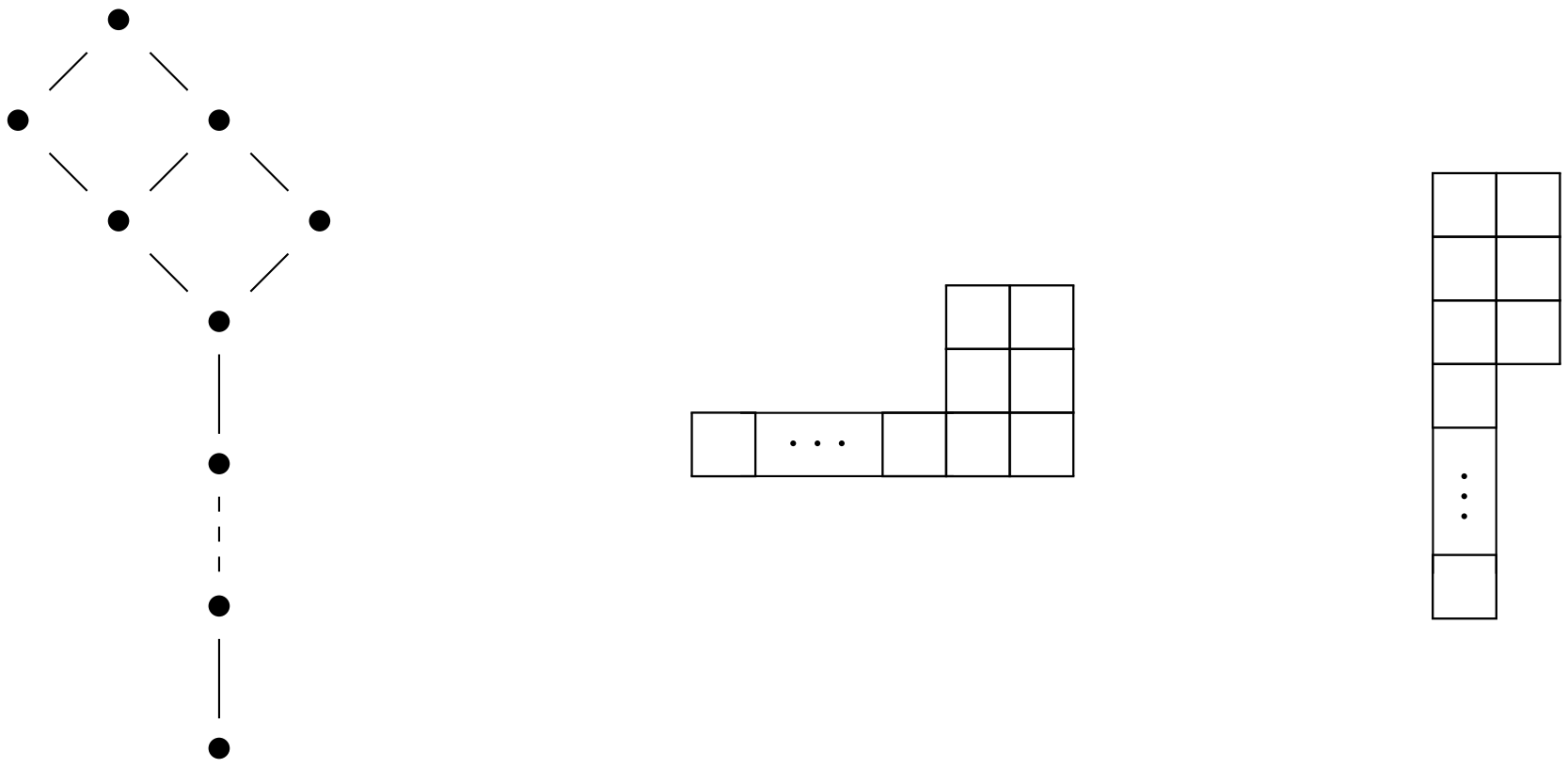
\begin{figure}

   \begin{center}
       \begin{tikzpicture}
           \node at (0,0) (top) {$\bullet$};
           \node [below left of=top] (r11) {$\bullet$};
           \node [below right of=top] (r12) {$\bullet$};
           \node [below right of=r11] (r21) {$\bullet$};
           \node [below right of=r12] (r22) {$\bullet$};
           \node [below right of=r21] (bottom) {$\bullet$};
           \node [below of=bottom] (t1) {$\bullet$};
           \node [below of=t1] (t2) {$\bullet$};
           \node [below of=t2] (t3) {$\bullet$};

           \draw (top) -- (r11) -- (r21) -- (bottom) -- (r22) -- (r12) -- (top);
           \draw (r21) -- (r12);
           \draw (bottom) -- (t1);
           \draw (t2) -- (t3);
           \draw[dashed] (t1) -- (t2);
       \end{tikzpicture}
        \hspace{2cm}
        \raisebox{2cm}{\begin{tikzpicture}
            \node at (0,0) {$\begin{ytableau}
                \none & \none & \none & \none & \nonumber & \nonumber \\
                \none & \none & \none & \none & \nonumber & \nonumber \\
                \nonumber & \none & \none & \nonumber & \nonumber & \nonumber \\
            \end{ytableau}$};
            \node at (-0.425,-0.45) {$\cdots$};
            \draw (-1,-0.225) -- (0.5,-0.225);
            \draw (-1,-0.67) -- (0.5,-0.67);
        \end{tikzpicture}}
        \hspace{2cm}
        \raisebox{1cm}{\begin{tikzpicture}
            \node at (0,0) {$\begin{ytableau}
                \nonumber & \nonumber \\
                \nonumber & \nonumber \\
                \nonumber & \nonumber \\
                \nonumber \\
                \none \\
                \none \\
                \nonumber
            \end{ytableau}$};
            \node at (-0.225,-0.6) {$\vdots$};
            \draw (-0.445,-0.225) -- (-0.445,-1.25);
            \draw (0,-0.225) -- (0,-1.25);
        \end{tikzpicture}}
    \end{center}
\caption{A type \akplus poset and two associated ways of drawing it as a modified tableau, with either a horizontal or vertical tail.}
\label{fig:akplus-stuff}
\end{figure}

   We now consider a deformation of the type A poset that still results in a d-complete poset, namely, the poset formed by adding a tail  consisting of $k$ elements to the bottom of a rectangular type A poset. We call this a type \akplus poset.  We draw an example of a type \akplus poset, and a way of drawing it in a modified tableau notation, side by side in Figure \ref{fig:akplus-stuff}.  

Note that to perform JDT slides on the latter shape, we rectify first into the corner of the rectangle and then leftwards into the ``tail''.

\begin{definition}
    For a type A$^{k+}$ standard tableau, define its \textbf{type A part} to be the boxes that occur in the rectangle part (rather than the tail).
\end{definition}

We now introduce a notion of a ballot, or Littlewood--Richardson, tableau (filling) in type \akplus.  We do so in a way such that every ballot tableau corresponds to a unique dual equivalence class, so that determining a local algorithm for coswitching dual equivalence classes will reduce to finding an algorithm on the ballot tableaux.  

\begin{figure}[b]
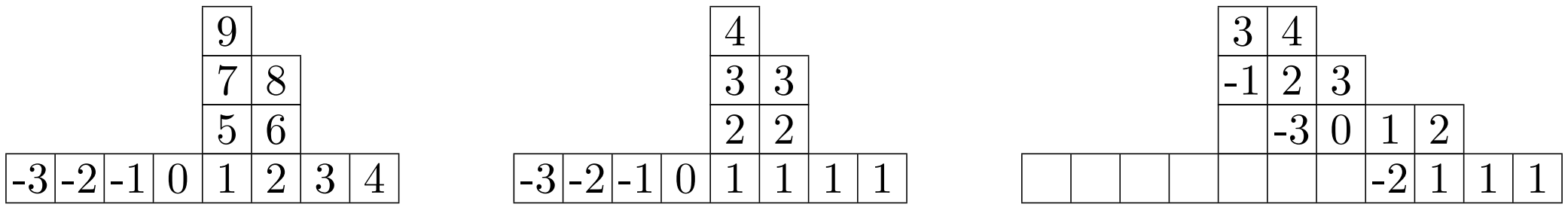

$$\young(::::9,::::78,::::56,{{\text{-}3}}{{\text{-}2}}{{\text{-}1}}{{0}}1234) \hspace{1cm} \young(::::4,::::33,::::22,{{\text{-}3}}{{\text{-}2}}{{\text{-}1}}{{0}}1111)  \hspace{1cm} \young(::::34,::::{{\text{-}1}}23,::::\nonumber {{\text{-}3}}012,\nonumber \nonumber \nonumber \nonumber\nonumber \nonumber \nonumber {{\text{-}2}}111)$$
    \caption{A canonical standard tableau of straight shape in type \akplus, its destandardization, and a ballot tableau that rectifies to the middle tableau.}
    \label{fig:akplus}
\end{figure}

Following the idea of standardization from Type A (see Figure \ref{fig:ballot}), we consider an arbitrary straight shape on this poset and choose the canonical labeling to be that which labels the tail by $-(k-1),\ldots,-3,-2,-1,0$ and then the remaining squares with $1,\ldots,n$ in order from left to right across each row, filling the rows from bottom to top.  An example is shown in Figure \ref{fig:akplus} at left.  We note that we can destandardize the ``type A part'' as in type A, and any outer slides will make a ballot tableau among the positive letters, as shown in Figure \ref{fig:akplus}.

Since there is only one way the negative numbers can be placed in the tail, outer slides of the tableau in Figure \ref{fig:akplus} at right give one representative for each dual equivalence class in any skew shape.  We therefore define ballotness as follows, with an example given in Figure \ref{fig:akplus}.

\begin{definition}
    A \textbf{type A$^{k+}$ ballot tableau} is a skew tableau in the type $A^{k+}$ poset whose boxes are filled with the letters $-k+1<-k+2<\ldots<0<1<2<\ldots$ which is semistandard in the usual ordering, with the following property: the word $w_0$ formed by removing the $-n+1,\ldots,0$ entries from the reading word $w$ and unpriming all primed entries is ballot in type A.
\end{definition}

We now can state and prove our type \akplus coswitching algorithm.

\begin{theorem}
    Suppose $T$ is a type A$^{k+}$ ballot tableau extending a type A$^{k+}$ tableau $X$ with entries $x_1,\ldots,x_n$. 
 Then $\coswitch_{\mathrm{A}^{k+}}(X,T)$ may be computed with the following algorithm, where at each step we call $T$ the remaining outer tableau after switching some of its elements with the $X$ elements, and we call $X$ the tableau of boxes containing $\{x_1,\ldots,x_n\}$.  Set $T'=\emptyset$ to start, and we will add to $T'$ throughout.

    \begin{itemize}
        \item \textbf{Phase 1:} 
        Define $X'=X\setminus{x_1,\ldots,x_i}$ where $i=\min(|X|,k-|T'|)$. Let $t$ be the smallest entry of $T$ and compute $\coswitch_\mathrm{A}(X',t)$ using the type A algorithm, treating $t$ as $1$.
        \item \textbf{Phase 2:} Swap $x_j$ and $t$ for $j=i,i-1\ldots,1$.  Add $t$ to $T'$.  If $T'=\{-(k-1),-(k-2),\ldots,-2,-1,0\}$, proceed to Phase 3. Otherwise, repeat Phases 1-2.
        \item \textbf{Phase 3:} Use the type A algorithm to compute $\coswitch_\mathrm{A}(X,T)$.
    \end{itemize}
\end{theorem}

\begin{example}  Below is an example of type \akplus coswitching where $k=3$. 
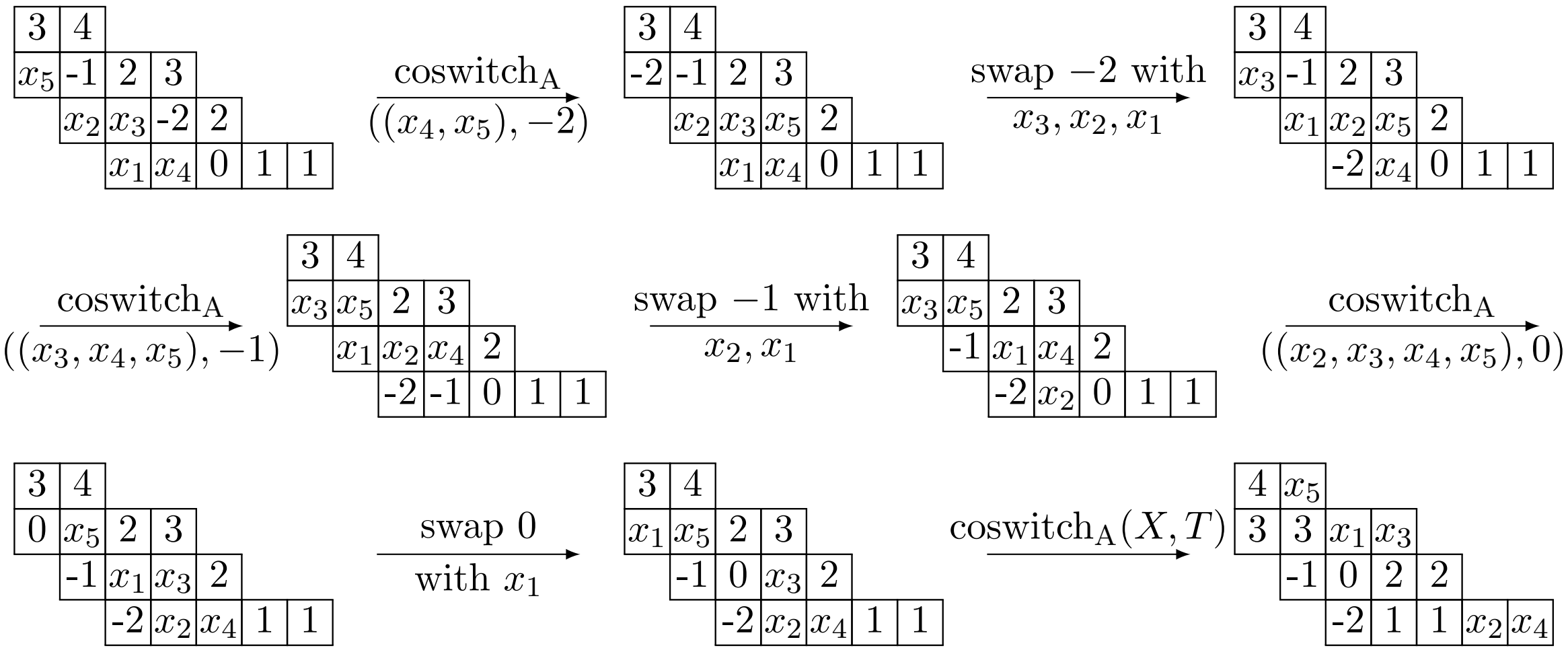
\begin{center}
    \begin{tikzpicture}
        \node at (0,0) {\begin{ytableau}
            3 & 4 \\
            x_5 & \text{-}1 & 2 & 3 \\
            \none & x_2 & x_3 & \text{-}2 & 2 \\
            \none & \none & x_1 & x_4 & 0 & 1 & 1
        \end{ytableau}};
        \draw[-{latex}] (2,0) -- ++(2,0);
        \node at (3,0.25) {coswitch$_\mathrm{A}$};
        \node at (3,-0.25) {$((x_4,x_5),-2)$};
        \node at (6,0) {\begin{ytableau}
            3 & 4 \\
            \text{-}2 & \text{-}1 & 2 & 3 \\
            \none & x_2 & x_3 & x_5 & 2 \\
            \none & \none & x_1 & x_4 & 0 & 1 & 1
        \end{ytableau}};
        \draw[-{latex}] (8,0) -- ++(2,0);
        \node at (9,0.25) {swap $-2$ with};
        \node at (9,-0.25) {$x_3,x_2,x_1$};
        \node at (12,0) {\begin{ytableau}
            3 & 4 \\
            x_3 & \text{-}1 & 2 & 3 \\
            \none & x_1 & x_2 & x_5 & 2 \\
            \none & \none & \text{-}2 & x_4 & 0 & 1 & 1
        \end{ytableau}};
    \end{tikzpicture}
\end{center}

\begin{center}
    \begin{tikzpicture}
        \draw[-{latex}] (-4,0) -- ++(2,0);
        \node at (-3,0.25) {coswitch$_\mathrm{A}$};
        \node at (-3,-0.25) {$((x_3,x_4,x_5),-1)$};
        \node at (0,0) {\begin{ytableau}
            3 & 4 \\
            x_3 & x_5 & 2 & 3 \\
            \none & x_1 & x_2 & x_4 & 2 \\
            \none & \none & \text{-}2 & \text{-}1 & 0 & 1 & 1
        \end{ytableau}};
        \draw[-{latex}] (2,0) -- ++(2,0);
        \node at (3,0.25) {swap $-1$ with};
        \node at (3,-0.25) {$x_2,x_1$};
        \node at (6,0) {\begin{ytableau}
            3 & 4 \\
            x_3 & x_5 & 2 & 3 \\
            \none & \text{-}1 & x_1 & x_4 & 2 \\
            \none & \none & \text{-}2 & x_2 & 0 & 1 & 1
        \end{ytableau}};
        \draw[-{latex}] (8.25,0) -- ++(2.5,0);
        \node at (9.5,0.25) {coswitch$_\mathrm{A}$};
        \node at (9.5,-0.25) {$((x_2,x_3,x_4,x_5),0)$};
    \end{tikzpicture}
\end{center}

\begin{center}
    \begin{tikzpicture}
        
        \node at (0,0) {\begin{ytableau}
            3 & 4 \\
            0 & x_5 & 2 & 3 \\
            \none & \text{-}1 & x_1 & x_3 & 2 \\
            \none & \none & \text{-}2 & x_2 & x_4 & 1 & 1
        \end{ytableau}};
        \draw[-{latex}] (2,0) -- ++(2,0);
        \node at (3,0.25) {swap $0$};
        \node at (3,-0.25) {with $x_1$};
        \node at (6,0) {\begin{ytableau}
            3 & 4 \\
            x_1 & x_5 & 2 & 3 \\
            \none & \text{-}1 & 0 & x_3 & 2 \\
            \none & \none & \text{-}2 & x_2 & x_4 & 1 & 1
        \end{ytableau}};
        \draw[-{latex}] (8,0) -- ++(2,0);
        \node at (9,0.25) {coswitch$_\mathrm{A}(X,T)$};
        \node at (12,0) {\begin{ytableau}
            4 & x_5 \\
            3 & 3 & x_1 & x_3 \\
            \none & \text{-}1 & 0 & 2 & 2 \\
            \none & \none & \text{-}2 & 1 & 1 & x_2 & x_4
        \end{ytableau}};
    \end{tikzpicture}
\end{center}
\end{example}

\begin{proof}
    We first show we can reduce to the case where $X$ is a straight shape.  To do so, we need to show that each of the steps in Phases 1--3 are coplactic.  In particular, we use a dynamically changing total order on the elements of $X\sqcup T$ in order to think of the union as one tableau and perform JDT slides on the union, and show that with respect to these slides, the algorithms are unchanged.  
    
    The ordering is defined as follows.  At the start of the algorithm, we assume all elements of $X$ are less than those in $T$.  After a step of Phase 1, the $t$ that has been coswitched past $X'$ is now considered to have a lower value than the entries in $X'$ but still higher than $x_1,\ldots,x_i$.  After each step of Phase 2, we demote $t$ in the ordering to be less than $x_j$ (but still higher than $x_{j-1}$ if it exists).  At the start of Phase 3, the entries $-(k-1),\ldots,-3,-2,-1,0$ of $T$ have been moved past $X$ and are considered less than the elements of $X$, which are then less than the remaining elements of $T$.  The last step is known to be coplactic from \cite{bigpaper}, with the ordering specified.   

    The coswitch computation in Phase 1 is known to be coplactic \cite{bigpaper}.  Then, the Phase 2 swaps, along with the reordering described above, are equivalent to simply renaming $x_j$ as $t$ and vice versa but also keeping the relative order of the boxes the same, which clearly commutes with JDT slides.  Then, at the start of Phase 3, since we have $k$ elements from $T$ as an inner tableau in our diagram, no element in $X$ or any positive element of $T$ can be in the tail.  Thus Phase 3 uses only the type A algorithm, which is coplactic. Thus, our entire algorithm is coplactic, and we will prove the theorem in the case where $X$ is straight shape. The skew case follows. 

    For $X$ a straight shape, we have two cases: $|X|>k$ and $|X|\le k$.  For $|X|>k$, we have $i=k-|T'|$ at each step, so we have entries $x_1,\ldots,x_k$ in the tail and the remaining entries form a type $A$ straight shape tableau $X'$ in the rectangle.  Then, $T$ forms a skew shape extending $X'$. To switch $X$ and $T$ (which matches coswitching by definition in the rectified case), we first switch $t=-(k-1)$ in $T$ past $X'$, which matches the Phase 1 description, and then switch it past each of $x_k,\ldots,x_1$ to move $t$ to the end of the tail, as prescribed by Phase 2.  We repeat this process until $-(k-1),-(k-2),\ldots,-2,-1,0$ are in the tail and all of $X$ and the positive entries in $T$ form a straight shape in the rectangle.  We then switch $X$ and $T$, as in Phase 3.  Thus the algorithm matches for $|X|>k$.

    If $|X|\le k$, we have less than $k$ elements in $X$ in the tail, so initially we have $i=|X|$ in Phase 1, and $X'$ is the empty set.  In other words, we repeat Phase 2 switches to rectify the negative entries into the tail until some $x$ entries enter the rectangle, at which point the proof proceeds as above.
\end{proof}

\begin{corollary}
    In the case that $X$ is a single box labeled $x$, $X'=\emptyset$, so there is no Phase 1. Phase 2 swaps $x$ past all nonpositive entries of $T$ in increasing order, and then, in accordance with Phase 3, we compute $\coswitch_\mathrm{A}(x,T')$, where $T'$ consists of the positive entries of $T$.
\end{corollary}

We can apply the definitions and algorithms in this section to the type B case. To do so, we add the same tail of negative entries to a type B poset/tableau and modify the type \akplus algorithm to a type B$^{k+}$ algorithm by using the type B algorithms \cite{bigpaper} where applicable instead.

\section{Bouquets} \label{sec:bouquets}

Recall from the introduction that a general $d$-complete poset is formed by taking slant sums of the 15 irreducible types to form a tree structure with a unique minimal root.  We now give a complete algorithm for coswitching on \textbf{bouquets} of type A and B irreducibles, formed by tree structures in which there is only one level of slant irreducibles above the minimum element.  We focus on the type A case here, and note that the algorithms can be generalized to bouquets including type B flowers by substituting the type B algorithm from \cite{bigpaper} for type A in all appropriate places.

\begin{definition}
    A \textbf{flower} is a \dcomplete poset formed by adding a chain of minimal elements below the minimum element $x$ of a slant irreducible poset $P$.  We call the chain the \textbf{stem} of the flower. 
    
    More precisely, the flower $P^{n+}$ is the poset $P\cup \{1,2,\ldots,n\}$ where $1,2,\ldots,n$ are totally ordered by their value and $n< x=\min(P)$.   
\end{definition}

We now focus on a specific type of $d$-complete poset formed by combining flowers at a common minimal element, which we call a \textbf{bouquet}.

\begin{definition}
    A \textbf{bouquet} $\mathfrak{B}$ is a $d$-complete poset formed by a collection of flowers $\F_1,\F_2,\ldots,\F_m$ with minima $x_1,\ldots,x_m$, formed by adding a new global minimum element $x$ that each of $x_1,\ldots,x_m$ cover.  We call the global minimum the \textbf{root} of the bouquet.
\end{definition}

In what follows we will focus on bouquets of type $A^{k+}$ posets.

\begin{example} The following is an example of a bouquet of type A$^{n+}$ flowers (where $n$ may vary between the flowers):
    
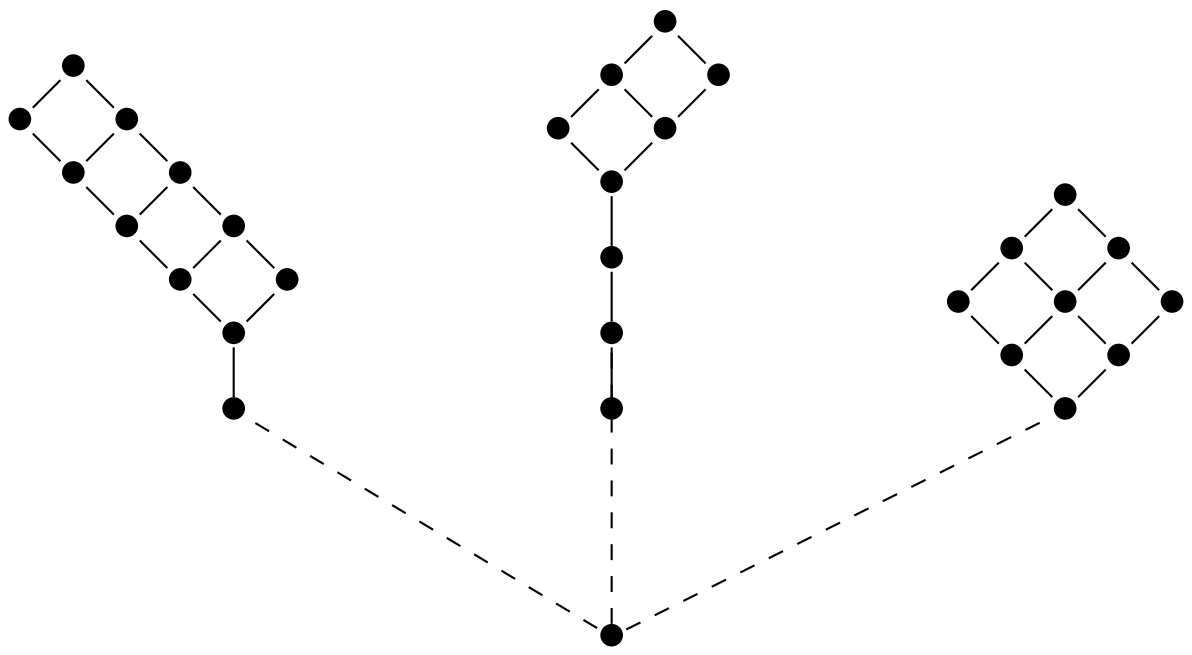
\begin{center}
        \begin{tikzpicture}[node distance=0.5cm and 0.5cm,,outer sep=0pt, inner sep= 0pt]]
            \node (bottom) at (0,0) {$\bullet$};
            \node [above of=bottom] (t1) {$\bullet$};
            \node [above of=t1] (t2) {$\bullet$};
            \node [above left of=t2] (r11) {$\bullet$};
            \node [above right of=t2] (r12) {$\bullet$};
            \node [above right of=r11] (r21) {$\bullet$};
            \node [above right of=r12] (r22) {$\bullet$};
            \node [above right of=r21] (top) {$\bullet$};
            \node [below of=bottom] (extra bottom) {$\bullet$};

            \draw (bottom)--(t1)--(t2)--(r11)--(r21)--(top);
            \draw (t2)--(r12)--(r21);
            \draw (r12)--(r22)--(top);
            \draw (extra bottom)--(bottom);

            \node (bottom2) at (3,-0.5) {$\bullet$};
            \node [above left of=bottom2] (row11) {$\bullet$};
            \node [above right of=bottom2] (row12){$\bullet$};
            \node [above left of=row11] (row21) {$\bullet$};
            \node [above right of=row11] (row22) {$\bullet$};
            \node [above right of=row12] (row23) {$\bullet$};
            \node [above right of=row21] (row31) {$\bullet$};
            \node [above right of=row22] (row32) {$\bullet$};
            \node [above right of=row31] (top2) {$\bullet$};

            \draw (bottom2)--(row11)--(row21)--(row31)--(top2);
            \draw (row11)--(row22)--(row31);
            \draw (bottom2)--(row12)--(row22)--(row32)--(top2);
            \draw (row12)--(row23)--(row32);

            \node (bottom3) at (-2.5,0) {$\bullet$};
            \node [above left of=bottom3] (roow11) {$\bullet$};
            \node [above right of=bottom3] (roow12) {$\bullet$};
            \node [above left of=roow11] (roow21) {$\bullet$};
            \node [above right of=roow11] (roow22) {$\bullet$};
            \node [above left of=roow21] (roow31) {$\bullet$};
            \node [above right of=roow21] (roow32) {$\bullet$};
            \node [above left of=roow31] (roow41) {$\bullet$};
            \node [above right of=roow31] (roow42) {$\bullet$};
            \node [above right of=roow41] (top3) {$\bullet$};
            \node [below of=bottom3] (eb1) {$\bullet$};

            \draw (eb1)--(bottom3)--(roow11)--(roow21)--(roow31)--(roow41)--(top3);
            \draw (bottom3)--(roow12)--(roow22)--(roow32)--(roow42)--(top3);
            \draw (roow11)--(roow22);
            \draw (roow21)--(roow32);
            \draw (roow31)--(roow42);

            \node (total bottom) at (0,-2) {$\bullet$};

            \draw[dashed] (total bottom)--(eb1);
            \draw[dashed] (total bottom)--(bottom2);
            \draw[dashed] (total bottom)--(bottom);
        \end{tikzpicture}
    \end{center}

In tableau notation, we can visualize the above poset as follows, where the common minimal element can be rectified into from any of the other stems.

    \begin{center}
    \ytableausetup{boxsize=0.35cm}
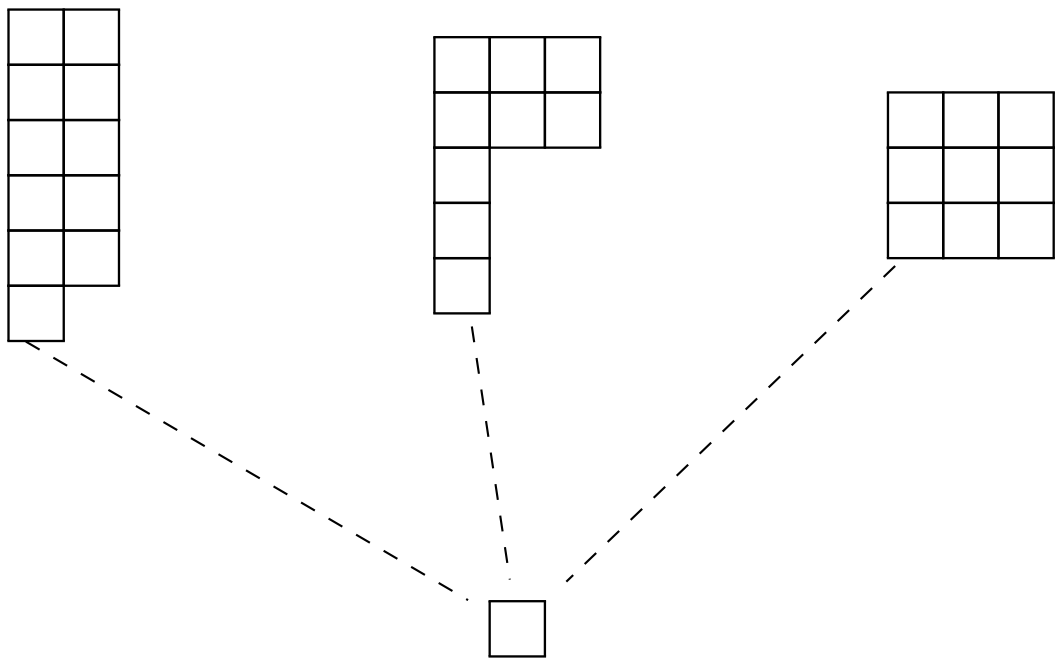
        \begin{tikzpicture}
            \node (tableau1) at (-3,0){\begin{ytableau}
                \nonumber & \nonumber \\
                \nonumber & \nonumber \\
                \nonumber & \nonumber \\
                \nonumber & \nonumber \\
                \nonumber & \nonumber \\
                \nonumber
            \end{ytableau}};

            \node (tableau2) at (0,0){\begin{ytableau}
                \nonumber & \nonumber & \nonumber \\
                \nonumber & \nonumber & \nonumber \\
                \nonumber \\
                \nonumber \\
                \nonumber \\
            \end{ytableau}};

            \node (tableau3) at (3,0){\begin{ytableau}
                \nonumber & \nonumber & \nonumber \\
                \nonumber & \nonumber & \nonumber \\
                \nonumber & \nonumber & \nonumber \\
            \end{ytableau}};

            \node (warpbox) at (0,-3){\begin{ytableau}
                \nonumber
            \end{ytableau}};

            \draw[dashed] (-3.25,-1.1)--(warpbox);
            \draw[dashed] (-0.3,-1)--(warpbox);
            \draw[dashed] (2.5,-0.6)--(warpbox);
        \end{tikzpicture}
    \end{center}
\end{example}

We now define the notion of a ballot tableau on a type \akplus bouquet.  Following the same reasoning as for type \akplus, there is a correspondence between dual equivalence classes and the tableaux defined below.  

\begin{definition}
    A \textbf{ballot skew tableau} on a type \akplus bouquet is a skew shape along with a labeling of the boxes with exactly one box labeled $-\infty$, and the remaining boxes labeled by integers, with the following properties.
    \begin{itemize}
        \item If we restrict to the boxes in any given flower of type \akplus (for a specific $n$ given by the flower), we have a type \akplus ballot tableau.
        \item It is semistandard where $-\infty$ is considered smaller than all integers.
    \end{itemize}
\end{definition}
\begin{example}\label{ex:bouquet}
Below is an example of a chain of Young tableaux $(X,T)$ on a type \akplus bouquet, where $X$ is standard and $T$ is ballot. 
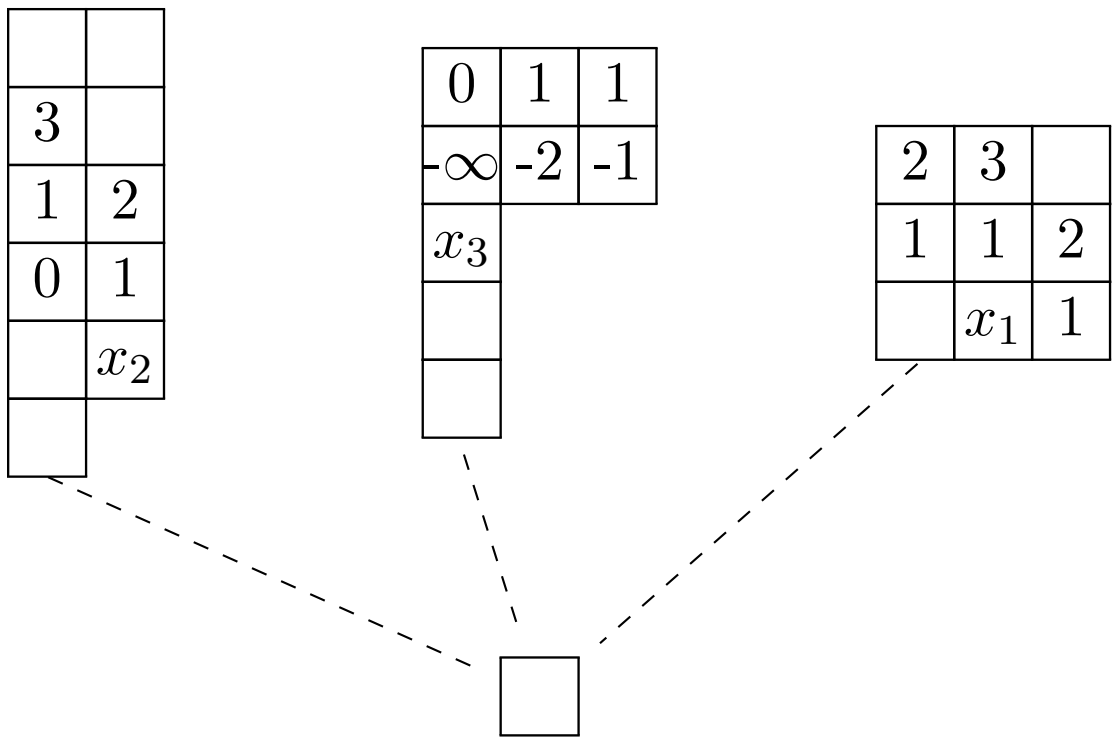
\begin{center}
\ytableausetup{boxsize=0.5cm}
    \begin{tikzpicture}
        \node (tableau1) at (-3,0){\begin{ytableau}
                \nonumber & \nonumber \\
                3 & \nonumber \\
                1 & 2\nonumber \\
                0 & 1 \\
                \nonumber & x_2 \\
                \nonumber
        \end{ytableau}};

            \node (tableau2) at (0,0){\begin{ytableau}
                0 & 1 & 1 \\
                \text{-}\infty & \text{-}2 & \text{-}1 \\
                x_3 \\
                \nonumber \\
                \nonumber \\
            \end{ytableau}};

            \node (tableau3) at (3,0){\begin{ytableau}
                2 & 3 & \nonumber \\
                1 & 1 & 2 \\
                \nonumber & x_1 & 1 \\
            \end{ytableau}};

            \node (warpbox) at (0,-3){\begin{ytableau}
                \nonumber
            \end{ytableau}};

            \draw[dashed] (-3.25,-1.55)--(warpbox);
            \draw[dashed] (-0.5,-1.4)--(warpbox);
            \draw[dashed] (2.5,-0.8)--(warpbox);
    \end{tikzpicture}
\end{center}
\end{example}

\begin{theorem}\label{thm:bouquets}
    Let $X$ and $T$ be nonempty poset labelings on a type \akplus bouquet $\mathfrak{B}$ with root $r$.  Let $\F_1$ be the flower containing $x_1$ (if $x_1$ is not in $r$) and let $\F_2$ be the flower containing $-\infty$.  We may compute $\coswitch_{\mathfrak{B}}(X,T)$ in the following way:
    \begin{enumerate}
        \item For each flower that does not contain $-\infty$ or $x_1$, coswitch $X$ and $T$ using the appropriate type \akplus algorithm, ignoring all other flowers and $r$.  (Only a subset of $x_i$'s appear in each the flower, and we apply the algorithm to the $x_i$'s as they appear in order.)
        \item If either $x_1$ is in the root $r$ or $\F_1=\F_2$,  coswitch in $\F_2\cup r$ by applying the type $A^{(n+1)+}$ algorithm to the corresponding subsets of $X$ and $T$.  Here, we treat $-\infty$ as $-n$.
        \item If $-\infty$ and $x_1$ are \textbf{not} in the same flower, let $\F_1$ contain $x_1$ and $\F_2$ contain $-\infty$:
        \begin{enumerate}
            \item In $\F_2$, apply the type \akplus algorithm, but after $-\infty$ has been moved past the elements of $X$ that are in the flower (at the end of the first Phase 2), swap $-\infty$ with $x_1$ in the bouquet before proceeding with the rest of the algorithm. 
            \item In $\F_1$, apply the appropriate \akplus algorithm (where $k$ is the stem length of $\F_1$ not including $r$), ignoring the $-\infty$. 
        \end{enumerate}
    \end{enumerate}
\end{theorem}

\begin{example}
We demonstrate this process on our previous example. The leftmost flower does not contain $-\infty$ or $x_1$, so it lies in step 1.
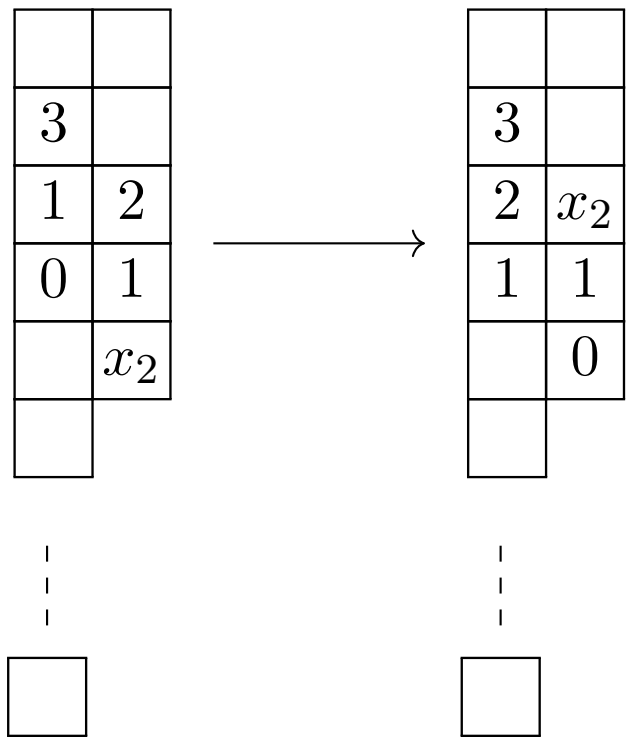
\begin{center}
\ytableausetup{boxsize=0.5cm}
    \begin{tikzpicture}
        \node (tableau1) at (0,0){\begin{ytableau}
                \nonumber & \nonumber \\
                3 & \nonumber \\
                1 & 2\nonumber \\
                0 & 1 \\
                \nonumber & x_2 \\
                \nonumber
        \end{ytableau}};

        \node (warpbox) at (-0.3,-3){\begin{ytableau}
            \nonumber
        \end{ytableau}};

        \draw[dashed] (-0.3,-2)--(warpbox);

        \draw[->] (0.8,0) -- (2.2,0);

        \node (tableau2) at (3,0){\begin{ytableau}
                \nonumber & \nonumber \\
                3 & \nonumber \\
                2 & x_2\nonumber \\
                1 & 1 \\
                \nonumber & 0 \\
                \nonumber
        \end{ytableau}};

        \node (warpbox2) at (2.7,-3){\begin{ytableau}
            \nonumber
        \end{ytableau}};

        \draw[dashed] (2.7,-2)--(warpbox2);
    \end{tikzpicture}
\end{center}

The middle and rightmost flowers contain $-\infty$ and $x_1$ respectively, so they fall under step 3.

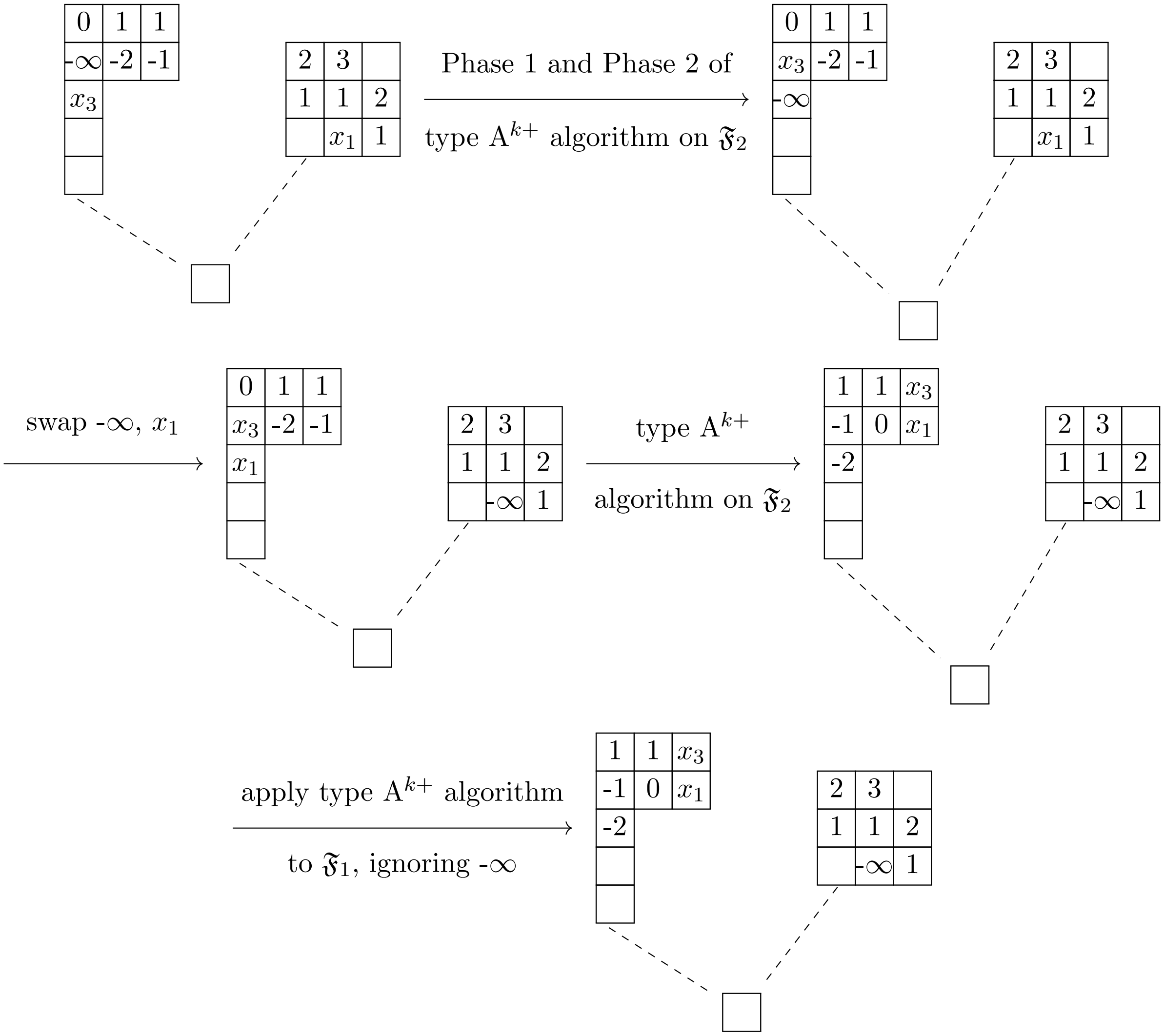
\begin{center}
    \begin{tikzpicture}
         \node (F1) at (0,0){\begin{ytableau}
                0 & 1 & 1 \\
                \text{-}\infty & \text{-}2 & \text{-}1 \\
                x_3 \\
                \nonumber \\
                \nonumber \\
            \end{ytableau}};

            \node (F2) at (3,0){\begin{ytableau}
                2 & 3 & \nonumber \\
                1 & 1 & 2 \\
                \nonumber & x_1 & 1 \\
            \end{ytableau}};

            \node (warpbox) at (1.2,-2.5){\begin{ytableau}
                \nonumber
            \end{ytableau}};

            \draw[dashed] (-0.6,-1.35)--(warpbox);
            \draw[dashed] (2.5,-0.8)--(warpbox);

            \draw[->] (4.1,0) -- (8.5,0);

            \node (F12) at (9.6,0){\begin{ytableau}
                0 & 1 & 1 \\
                x_3 & \text{-}2 & \text{-}1 \\
                \text{-}\infty \\
                \nonumber \\
                \nonumber \\
            \end{ytableau}};

            \node (F22) at (12.6,0){\begin{ytableau}
                2 & 3 & \nonumber \\
                1 & 1 & 2 \\
                \nonumber & x_1 & 1 \\
            \end{ytableau}};

            \node (warpbox2) at (10.8,-3){\begin{ytableau}
                \nonumber
            \end{ytableau}};

            \draw[dashed] (9,-1.35)--(warpbox2);
            \draw[dashed] (12.1,-0.8)--(warpbox2);

            \node at (6.3, 0.5) {Phase 1 and Phase 2 of};
            \node at (6.3,-0.5) {type \akplus algorithm on $\F_2$};
    \end{tikzpicture}
\end{center}

\begin{center}
    \begin{tikzpicture}
        \draw[->] (-3.8,0) -- (-1.1,0);
        \node at (-2.45,0.5) {swap $\text{-}\infty$, $x_1$};

        \node (F1) at (0,0){\begin{ytableau}
                0 & 1 & 1 \\
                x_3 & \text{-}2 & \text{-}1 \\
                x_1 \\
                \nonumber \\
                \nonumber \\
            \end{ytableau}};

            \node (F2) at (3,0){\begin{ytableau}
                2 & 3 & \nonumber \\
                1 & 1 & 2 \\
                \nonumber & \text{-}\infty & 1 \\
            \end{ytableau}};

            \node (warpbox) at (1.2,-2.5){\begin{ytableau}
                \nonumber
            \end{ytableau}};

            \draw[dashed] (-0.6,-1.35)--(warpbox);
            \draw[dashed] (2.5,-0.8)--(warpbox);

            \draw[->] (4.1,0) -- (7,0);

            \node (F12) at (8.1,0){\begin{ytableau}
                1 & 1 & x_3 \\
                \text{-}1 & 0 & x_1 \\
                \text{-}2 \\
                \nonumber \\
                \nonumber \\
            \end{ytableau}};

            \node (F22) at (11.1,0){\begin{ytableau}
                2 & 3 & \nonumber \\
                1 & 1 & 2 \\
                \nonumber & \text{-}\infty & 1 \\
            \end{ytableau}};

            \node (warpbox2) at (9.3,-3){\begin{ytableau}
                \nonumber
            \end{ytableau}};

            \draw[dashed] (7.5,-1.35)--(warpbox2);
            \draw[dashed] (10.6,-0.8)--(warpbox2);

            \node at (5.55, 0.5) {type \akplus};
            \node at (5.55,-0.5) {algorithm on $\F_2$};
    \end{tikzpicture}
\end{center}

\begin{center}
    \begin{tikzpicture}
        \draw[->] (-5.7,0) -- (-1.1,0);
        \node at (-3.4,0.5) {apply type \akplus algorithm};
        \node at (-3.4,-0.5) {to $\F_1$, ignoring $\text{-}\infty$};

        \node (F1) at (0,0){\begin{ytableau}
                1 & 1 & x_3 \\
                \text{-}1 & 0 & x_1 \\
                \text{-}2 \\
                \nonumber \\
                \nonumber \\
            \end{ytableau}};

            \node (F2) at (3,0){\begin{ytableau}
                2 & 3 & \nonumber \\
                1 & 1 & 2 \\
                \nonumber & \text{-}\infty & 1 \\
            \end{ytableau}};

            \node (warpbox) at (1.2,-2.5){\begin{ytableau}
                \nonumber
            \end{ytableau}};

            \draw[dashed] (-0.6,-1.35)--(warpbox);
            \draw[dashed] (2.5,-0.8)--(warpbox);
    \end{tikzpicture}
\end{center}

\end{example}

We now prove Theorem \ref{thm:bouquets}, using Example \ref{ex:bouquet} as a running example to illustrate the steps of the algorithm.

\begin{proof}
Let $X$ and $T$ be a pair of poset labelings on the bouquet.  

We analyze the output of $\coswitch_{\mathfrak{B}}(X,T)$ via rectifying, switching, and unrectifying.  We first rectify $X\sqcup T$, keeping track of where the vacated entries were by labeling their empty boxes. Note that $r$ is filled by $x_1$, the smallest element of $X$, after the rectification step.  Sliding into the root $r$ is the last step of rectification, so the flower $\F_1$ that originally contained $x_1$ (if $x_1$ is not in $r$) will now contain the largest tracking label.  (Note that if $x_1$ started in $r$ there is no rectification step at all.)  The rectification of Example \ref{ex:bouquet} is shown below.

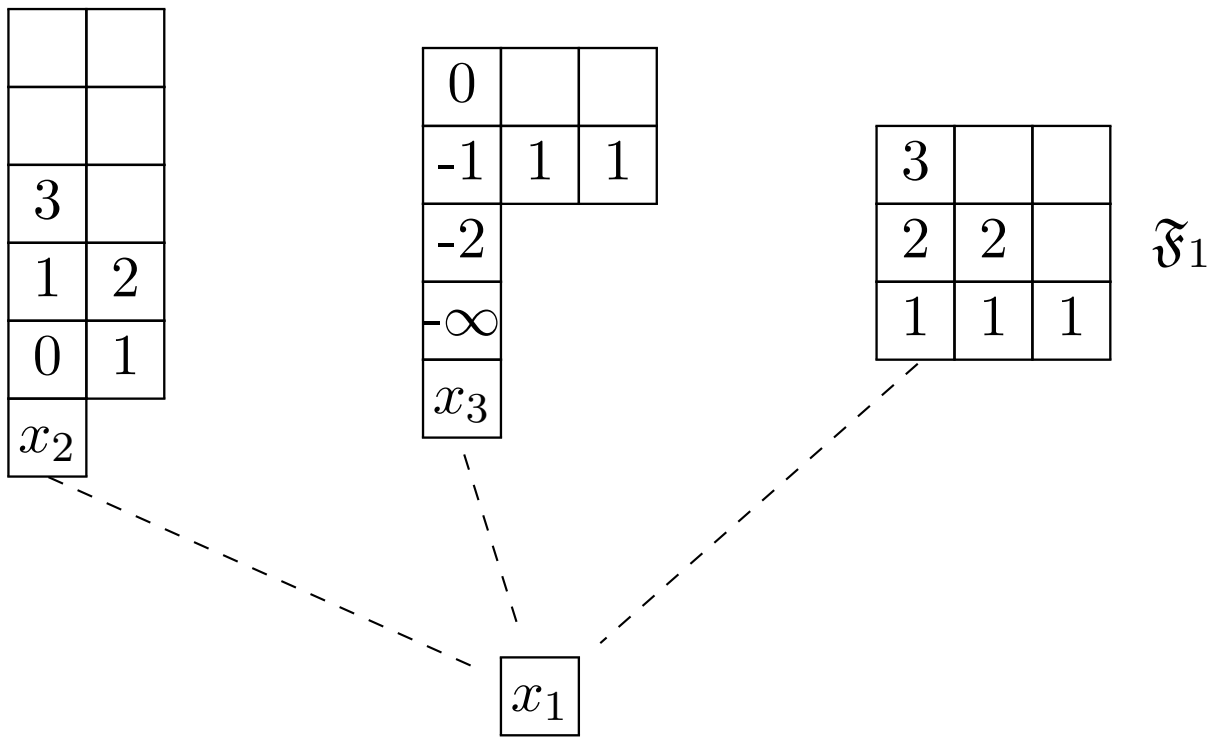
\begin{center}
\ytableausetup{boxsize=0.5cm}
    \begin{tikzpicture}
        \node (tableau1) at (-3,0){\begin{ytableau}
                \nonumber & \nonumber \\
                \nonumber & \nonumber \\
                3 & \nonumber \\
                1 & 2 \\
                0 & 1 \\
                x_2
        \end{ytableau}};

            \node (tableau2) at (0,0){\begin{ytableau}
                0 & \nonumber & \nonumber \\
                \text{-}1 & 1 & 1 \\
                \text{-}2 \\
                \text{-}\infty \\
                x_3 \\
            \end{ytableau}};

            \node (tableau3) at (3,0){\begin{ytableau}
                3 & \nonumber & \nonumber \\
                2 & 2 & \nonumber \\
                1 & 1 & 1 \\
            \end{ytableau}};

            \node at (4.25,0) {$\F_1$};

            \node (warpbox) at (0,-3){\begin{ytableau}
                x_1
            \end{ytableau}};

            \draw[dashed] (-3.25,-1.55)--(warpbox);
            \draw[dashed] (-0.5,-1.4)--(warpbox);
            \draw[dashed] (2.5,-0.8)--(warpbox);
    \end{tikzpicture}
\end{center}

Note that in the switching step, each of $x_2,\ldots,x_n$ remain in their original flower as they switch past $T$.

    As for $x_1$, since $-\infty$ is the smallest element of $T$, once we reach our final switching move (after we have already switched $x_n,\ldots,x_2$ past $T$), $-\infty$ must be at the bottom of one of the flowers' stems and covering $r$. Thus, in our final switching move, $-\infty$ slides into $r$, and $x_1$ ends up in the flower that originally contained $-\infty$, which we call $\F_2$.  Note that $\F_1$ and $\F_2$ may coincide. 

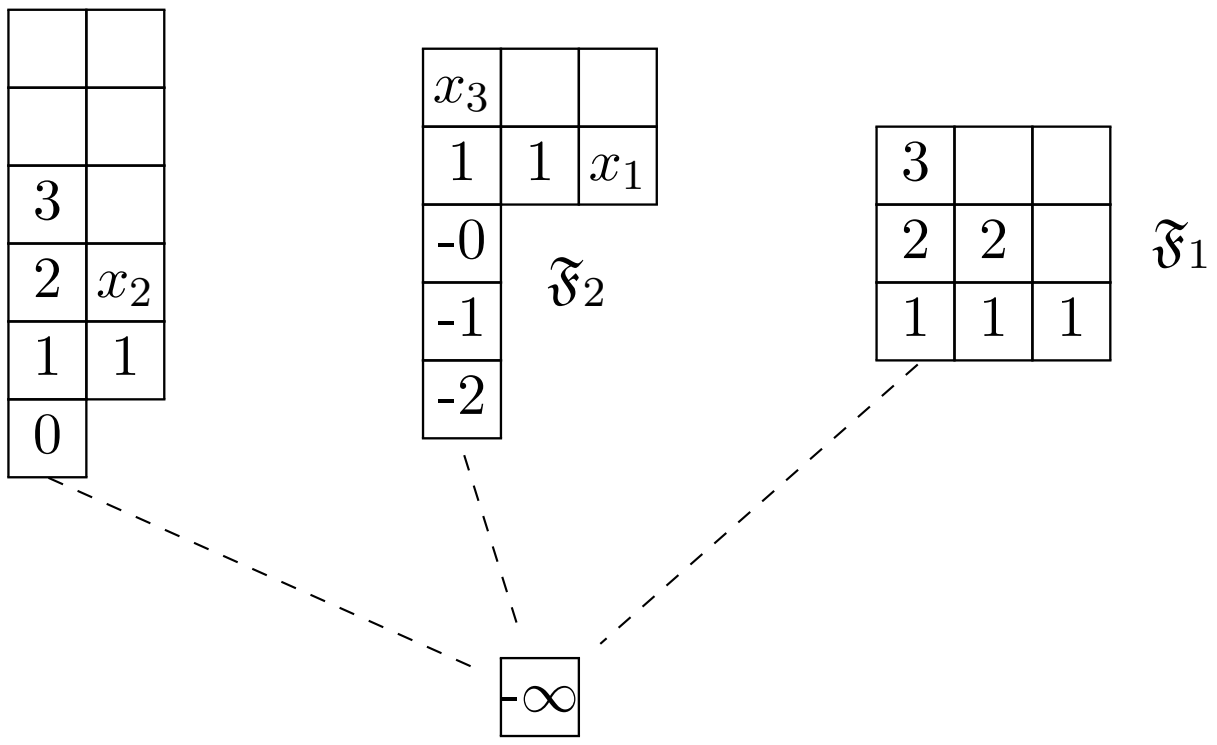
\begin{center}
\ytableausetup{boxsize=0.5cm}
    \begin{tikzpicture}
        \node (tableau1) at (-3,0){\begin{ytableau}
                \nonumber & \nonumber \\
                \nonumber & \nonumber \\
                3 & \nonumber \\
                2 & x_2 \\
                1 & 1 \\
                0
        \end{ytableau}};

            \node (tableau2) at (0,0){\begin{ytableau}
                x_3 & \nonumber & \nonumber \\
                1 & 1 & x_1 \\
                \text{-}0 \\
                \text{-}1 \\
                \text{-}2 \\
            \end{ytableau}};

            \node at (0.25,-0.25) {$\F_2$};

            \node (tableau3) at (3,0){\begin{ytableau}
                3 & \nonumber & \nonumber \\
                2 & 2 & \nonumber \\
                1 & 1 & 1 \\
            \end{ytableau}};

            \node (warpbox) at (0,-3){\begin{ytableau}
                \text{-}\infty
            \end{ytableau}};

            \node at (4.25,0) {$\F_1$};

            \draw[dashed] (-3.25,-1.55)--(warpbox);
            \draw[dashed] (-0.5,-1.4)--(warpbox);
            \draw[dashed] (2.5,-0.8)--(warpbox);
    \end{tikzpicture}
\end{center}

In the unrectification step, since $\F_1$ had the last tracking label, we perform our first outer slide into that box, moving the $-\infty$ up into $\F_1$'s stem (or the poset if there is no stem, as shown below). Therefore, any flowers that did not originally contain $x_1$ or $-\infty$ do not interact with any other flowers in the bouquet. They simply rectify into their stems, excluding $r$, switch the elements of $X$ and $T$ they contain, and unrectify. This is equivalent to applying the appropriate type \akplus algorithm to each of these flowers, as stated in Step 1 of \ref{thm:bouquets}.

If $\F_1=\F_2$ or $x_1$ started in $r$, the switching step moves $x_1$ into $\F_2$, and the first outer slide moves $-\infty$ back up into $\F_2$. Thus, the elements from $\F_2$ simply rectified into its stem with $r$ appended, switched, and then unrectified. This is equivalent to applying the appropriate type A$^{(k+1)}$ algorithm to $\F_2$ with $r$ appended, as stated in step 2 of \ref{thm:bouquets}.

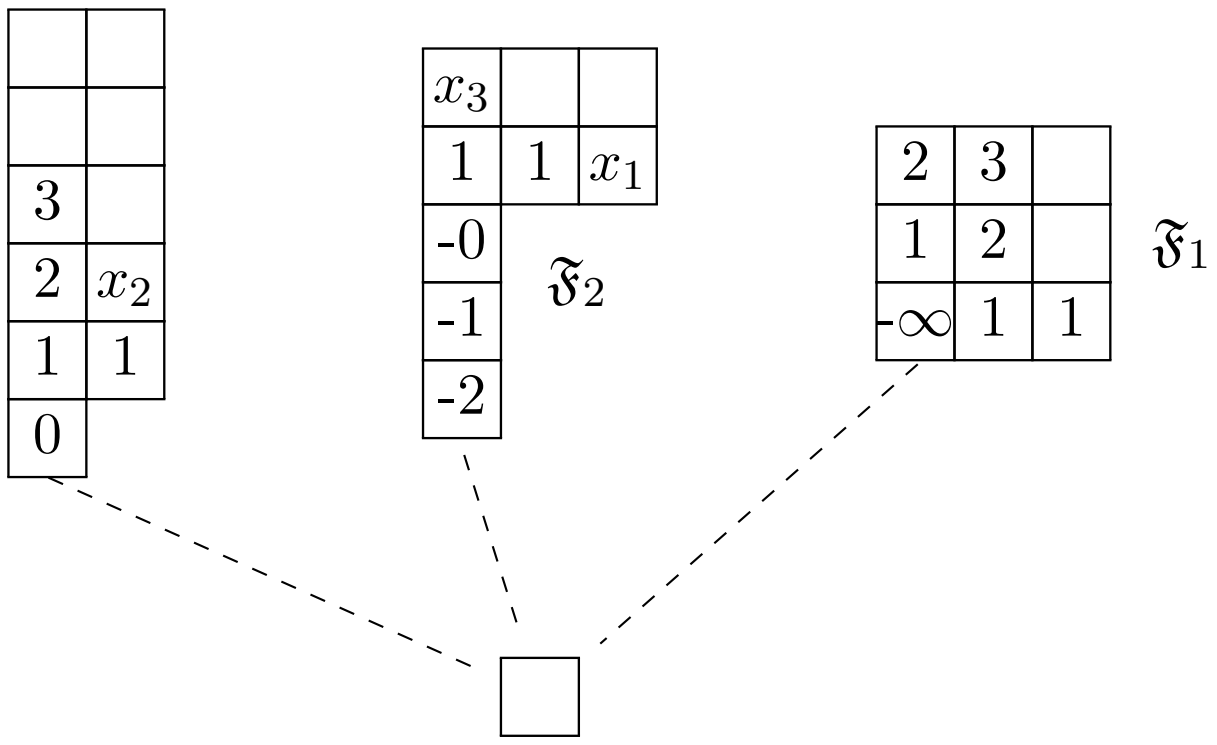
\begin{center}
\ytableausetup{boxsize=0.5cm}
    \begin{tikzpicture}
        \node (tableau1) at (-3,0){\begin{ytableau}
                \nonumber & \nonumber \\
                \nonumber & \nonumber \\
                3 & \nonumber \\
                2 & x_2 \\
                1 & 1 \\
                0
        \end{ytableau}};

            \node (tableau2) at (0,0){\begin{ytableau}
                x_3 & \nonumber & \nonumber \\
                1 & 1 & x_1 \\
                \text{-}0 \\
                \text{-}1 \\
                \text{-}2 \\
            \end{ytableau}};

            \node at (0.25,-0.25) {$\F_2$};

            \node (tableau3) at (3,0){\begin{ytableau}
                2 & 3 & \nonumber \\
                1 & 2 & \nonumber \\
                \text{-}\infty & 1 & 1 \\
            \end{ytableau}};

            \node (warpbox) at (0,-3){\begin{ytableau}
                \nonumber
            \end{ytableau}};

            \node at (4.25,0) {$\F_1$};

            \draw[dashed] (-3.25,-1.55)--(warpbox);
            \draw[dashed] (-0.5,-1.4)--(warpbox);
            \draw[dashed] (2.5,-0.8)--(warpbox);
    \end{tikzpicture}
\end{center}

Suppose instead that $\F_1\neq\F_2$.  We show that 3(a) describes the output in $\F_2$.  Let $X_2,-\infty, T_2$ be the elements in $\F_2$ to start in $(X,T)$, where $X_2$ is the subset of $X$ contained in $\F_2$ and $T_2$ is the subset of $T$ excluding $-\infty$.  After the rectification step, the elements of $X_2$ are rectified into the stem, and $-\infty$ is an outer corner of the rectified $X_2$.  So the first switching step can be thought of as switching $-\infty$ past $X_2$, now thinking of $-\infty$ as less than every element of $X_2$, which corresponds to the first steps of the type \akplus algorithm in the unrectified picture.  Then, to complete the switching step, $-\infty$ will switch with $x_1$, which in the unrectified picture corresponds to simply replacing $-\infty$ with $x_1$ (since these two shapes will unrectify the same way since $x_1$ is also less than every element of $X_2$). 
Thus the output in $\F_2$ corresponds to applying the type \akplus algorithm with an extra swap of $-\infty$ and $x_1$ at the appropriate step, as stated in step 3(a) of \ref{thm:bouquets}. 

We now show that $-\infty$ ends up where $x_1$ was in $\F_1$ and 3(b) holds.
Since the last tracking label was in $\F_1$, after $-\infty$ is switched into $r$ with $x_1$ in the switching step, the unrectification of this picture has $-\infty$ now the smallest entry in $\F_1$.  Thus it unrectifies the same way as $x_1$ would have, so it is equivalent to ignoring the box that contained $x_1$ (which is now $-\infty$) and performing a type \akplus algorithm to switch the remaining elements.
\end{proof}

We can modify the definitions and algorithms in this section to apply to bouquets of type B posets/tableau. We form a type B bouquet analogously to a type A bouquet, simply replacing the type \akplus posets/tableaux with type B$^{k+}$ posets/tableaux. The algorithm is modified by replacing type A or type \akplus algorithms with type B \cite{bigpaper} or type B$^{k+}$ algorithms where relevant. 

\section{Chaining two type A's together} \label{sec:slant}

We finally consider the problem of creating higher order trees beyond bouquets.  The algorithms appear to become quite complicated even for one such slant sum.   In particular, in this section we consider the $d$-complete posets formed by chaining two type A posets together with a slant sum at the ``acyclic elements'' \cite{Proctor-Classification}, which are the bottom right and top left element of a type A rectangle.  The two possible types of shapes look like:

$$\yng(5,5,5,5,8)\hspace{-0.01cm}\yng(6,6,6,6)\hspace{1cm} \text{OR} \hspace{1cm} \yng(5,5,5,5,1,1,6,6,6,6) $$

In other words, we have two type A rectangles joined by a chain of boxes either connecting the bottom of one rectangle to the lower right of another or to the upper left of another.  While the two constructions are identical as a class of posets, they will be treated differently for the purposes of defining semistandard and ballot tableaux for finding local algorithms for coswitching.  We call the left hand configuration above a \textbf{horizontal slant sum} the right hand configuration a \textbf{vertical slant sum}.

\subsection{Horizontal slant sums}

We first define the notion of a ballot tableau on this poset. 

\begin{definition}
    Consider a type A horizontal slant sum poset.  The \textbf{left} boxes are the boxes in the left hand rectangle above the first row, and the \textbf{right} consists of the remaining boxes.   A \textbf{rectified ballot tableau} for this shape is a labeled order ideal such that:
    \begin{itemize}
        \item The left boxes are filled with the unique ballot tableau of its shape on letters $2,3,4,\ldots$, and 
        \item The right boxes are filled with labels forming a type \akplus ballot tableau, where the negative numbers in the stem are also labeled with a subscript $1$ (indicating that they count as ``1'' entries in the left rectangle when unrectified).
    \end{itemize}
\end{definition}

An example is shown below, with the left boxes shaded.

$$
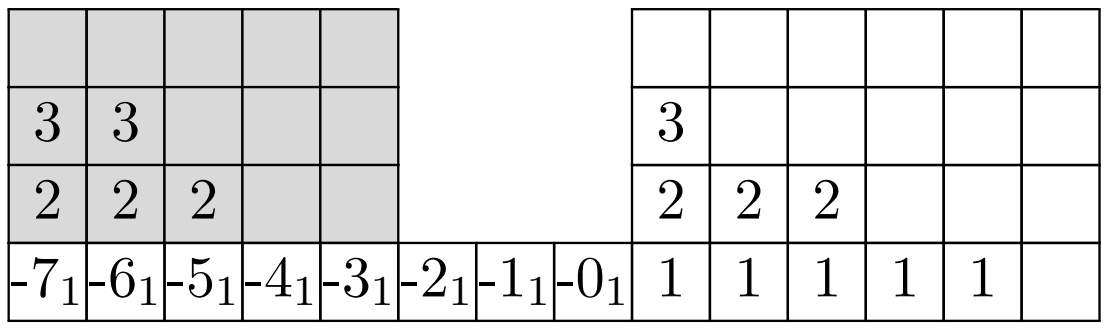
\begin{ytableau}
    *(gray!30) \nonumber  & *(gray!30)\nonumber & *(gray!30)\nonumber & *(gray!30)\nonumber & *(gray!30)\nonumber & \none & \none & \none \nonumber & \nonumber & \nonumber & \nonumber & \nonumber & \nonumber & \nonumber \\
    *(gray!30)3 & *(gray!30)3 & *(gray!30)\nonumber & *(gray!30)\nonumber & *(gray!30)\nonumber & \none & \none & \none & 3 & \nonumber & \nonumber & \nonumber & \nonumber & \nonumber \\
    *(gray!30)2 & *(gray!30)2 & *(gray!30)2 & *(gray!30)\nonumber & *(gray!30)\nonumber & \none & \none & \none & 2 & 2 & 2 & \nonumber & \nonumber & \nonumber \\
    \text{-}7_1 & \text{-}6_1 & \text{-}5_1 & \text{-}4_1 & \text{-}3_1 & \text{-}2_1 & \text{-}1_1 & \text{-}0_1 & 1 & 1 & 1 & 1 & 1 & \nonumber
\end{ytableau}$$

\begin{definition}
    A skew tableau of a horizontal slant sum poset is \textbf{ballot} if its JDT rectification is a rectified ballot tableau.
\end{definition}

In what follows, we will write L to denote the left boxes and R the right boxes of a tableau in question.

\begin{prop} \label{prop:horizontal}
    A skew tableau for a horizontal slant sum poset, formed by an $a_1\times b_1$ type A poset connected to a $a_2\times b_2$ poset by a chain of length $c$, is ballot if and only if its content consists of $0,-1,\ldots,-(b_1+c-1)$ (with subscripts $1$), plus numbers $1,2,3,\ldots$, such that:
    \begin{itemize}
        \item There is some $k$ for which $0,-1,-2,\ldots,-k$ appear in R and the remaining negative numbers appear in L.
        \item The tableau in R is type $A^{(k+1)+}$ ballot.
        \item The tableau in L is semistandard when we think of the negative numbers all as $1$s (their subscripts) and the negative numbers form a horizontal strip from least to greatest.  Moreover, it is ballot when restricted to the entries $2,3,4,\ldots$.
    \end{itemize}
\end{prop}

\begin{proof}
    We wish to show that these conditions are equivalent to rectifying to the ballot tableau.  Starting with a rectified ballot tableau, outer slides cannot move positive numbers from L into R.  Outer slides in L may move negative numbers up into L.  Since the negative numbers can be treated as a horizontal strip of $1$s for the purposes of JDT when restricted to the left of the bridge, they form a horizontal strip in L.  Thus there is some smallest $k$ for which $-k,\ldots,0$ are in R, and the rest form a horizontal strip in L.

    The remaining conditions are satisfied by the established facts about unrectifying type \akplus ballot tableaux (on the right) and type A ballot tableaux (on the left).  Thus every tableau that rectifies to the desired target satisfies the conditions.

    Conversely, if a tableau satisfies the conditions listed above, when we begin to rectify the right tableau, the negative numbers will descend into the chain and into the horizontal boxes under L, making a full horizontal strip of negative numbers including those on the left and right. Thus they rectify to the bottom row in the desired order.  The positive numbers rectify as desired because they began as ballot skew tableaux.  This completes the proof.
\end{proof}

\begin{definition}
    The \textbf{reading order} for the boxes in a type A horizontal slant sum is to read the left boxes in reading order, and then the right boxes in reading order.
\end{definition}

\begin{example}
    Below is a ballot skew tableau that rectifies to the example above.

    $$\begin{ytableau}
    *(gray!30) 2  & *(gray!30)3 & *(gray!30)\nonumber & *(gray!30)\nonumber & *(gray!30)\nonumber & \none & \none & \none & 1 & \nonumber & \nonumber & \nonumber & \nonumber & \nonumber \\
    *(gray!30)\nonumber & *(gray!30)2 & *(gray!30)3 & *(gray!30)\nonumber & *(gray!30)\nonumber & \none & \none & \none & \text{-1}_1 & 2 & 3 & \nonumber & \nonumber & \nonumber \\
    *(gray!30)\nonumber & *(gray!30)\nonumber & *(gray!30)\text{-}7_1 & *(gray!30)\text{-}6_1 & *(gray!30)2 & \none & \none & \none & \text{-}3_1 & 1 & 2 & 2 & \nonumber & \nonumber \\
    \nonumber & \nonumber & \nonumber & \nonumber & \nonumber & \nonumber & \nonumber & \text{-}5_1 & \text{-}4_1 & \text{-}2_1 & \text{0}_1 & 1 & 1 & 1
\end{ytableau}$$
Its reading word is $2323\text{-}7_1\text{-}6_121\text{-}1_123\text{-}3_1122\text{-}5_1\text{-}4_1\text{-}2_10_1111$.
\end{example}

\Yboxdim{0.3cm}
\begin{theorem}\label{thm:horizontal}
   Let $T$ be a skew ballot tableau in a horizontal slant sum poset in which $-n_1$ is the smallest negative number (so $n+1$ is the length of the tail in R), extending a single box containing $x$.   The coswitch of $x,T$ can be computed locally via the following algorithm.
\begin{itemize}
    \item \textbf{Setting 1:} If $-n_1$ is in L and is to the left of $x$ in reading order, swap $x$ with the largest nonpositive number in L to its left in reading order, and then proceed with the type A algorithm past the $2,3,4,\ldots$ entries, starting in Phase 1.
    \item \textbf{Setting 2:} If $x$ is to the left of $-n_1$ in reading order, or if $-n_1$ is in R, switch the $x$ past the $-n,-{n-1},\ldots,0$ in order as in the type \akplus algorithm, and then complete the type \akplus algorithm in the R tableau.
\end{itemize}
\end{theorem}

\begin{proof}
    In Setting $1$, after we rectify, $-n_1$ is just above $x$ and the remaining nonpositive numbers are to the right. In the switching step, we switch $x$ with $-n_1$, which corresponds in the unrectified setting to doing a type A Phase 1 hop past the horizontal strip of ``$1$''s (nonpositive numbers) in L.  Note that even if $x$ is in R to start, we still swap it with the rightmost element of the horizontal strip of nonpositive numbers in L, because in L it is equivalent to considering $x$ as already being rectified into the bridge and doing a coswitching step from there, since the rightmost nonpositive number will then be less than all other elements of R. Then, since in the rectified picture $x$ is in the bottom left corner of a ballot tableau consisting of letters from $2,3,4,\ldots$, we need only use type A switching in L (but starting at value $2$) to complete the coswitch.

    In Setting 2, when we rectify, the nonpositive numbers are all to the right of $x$ (which is in the lower left corner).  We swap the $x$ past each of the $-n,-n+1,\ldots,0$ until it is out of the tail of the R tableau, which corresponds in the skew tableau to doing Phase 1 (which does not occur for one box) and Phase 2 of the type \akplus algorithm.  Then in the rectified case, the nontail portion of R contains only 1's, 2s, etc., and we can complete our coswitch computation with type A switching, which corresponds to the end (Phase 4) of our type \akplus algorithm in the unrectified setting.
\end{proof}

\begin{example}
    We demonstrate this process with an $x$ added to our previous example. This example falls in Setting 2. 

    $$\begin{ytableau}
    *(gray!30) 2  & *(gray!30)3 & *(gray!30)\nonumber & *(gray!30)\nonumber & *(gray!30)\nonumber & \none & \none & \none & 1 & \nonumber & \nonumber & \nonumber & \nonumber & \nonumber \\
    *(gray!30)x & *(gray!30)2 & *(gray!30)3 & *(gray!30)\nonumber & *(gray!30)\nonumber & \none & \none & \none & \text{-1}_1 & 2 & 3 & \nonumber & \nonumber & \nonumber \\
    *(gray!30)\nonumber & *(gray!30)\nonumber & *(gray!30)\text{-}7_1 & *(gray!30)\text{-}6_1 & *(gray!30)2 & \none & \none & \none & \text{-}3_1 & 1 & 2 & 2 & \nonumber & \nonumber \\
    \nonumber & \nonumber & \nonumber & \nonumber & \nonumber & \nonumber & \nonumber & \text{-}5_1 & \text{-}4_1 & \text{-}2_1 & \text{0}_1 & 1 & 1 & 1
\end{ytableau}$$
We first move the $x$ past each nonpositive number:
$$\begin{ytableau}
    *(gray!30) 2  & *(gray!30)3 & *(gray!30)\nonumber & *(gray!30)\nonumber & *(gray!30)\nonumber & \none & \none & \none & 1 & \nonumber & \nonumber & \nonumber & \nonumber & \nonumber \\
    *(gray!30)\text{-}7_1 & *(gray!30)2 & *(gray!30)3 & *(gray!30)\nonumber & *(gray!30)\nonumber & \none & \none & \none & 0_1 & 2 & 3 & \nonumber & \nonumber & \nonumber \\
    *(gray!30)\nonumber & *(gray!30)\nonumber & *(gray!30)\text{-}6_1 & *(gray!30)\text{-}5_1 & *(gray!30)2 & \none & \none & \none & \text{-}2_1 & 1 & 2 & 2 & \nonumber & \nonumber \\
    \nonumber & \nonumber & \nonumber & \nonumber & \nonumber & \nonumber & \nonumber & \text{-}4_1 & \text{-}3_1 & \text{-}1_1 & x & 1 & 1 & 1
\end{ytableau}$$
And then apply type A coswitching to obtain the output below.
$$
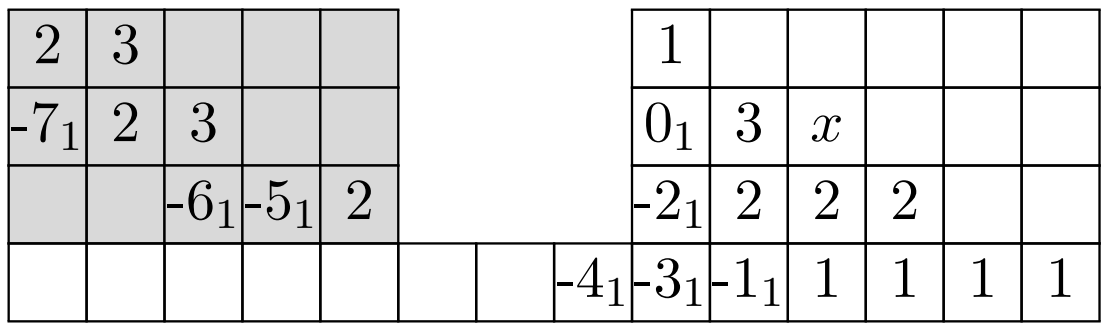
\begin{ytableau}
    *(gray!30) 2  & *(gray!30)3 & *(gray!30)\nonumber & *(gray!30)\nonumber & *(gray!30)\nonumber & \none & \none & \none & 1 & \nonumber & \nonumber & \nonumber & \nonumber & \nonumber \\
    *(gray!30)\text{-}7_1 & *(gray!30)2 & *(gray!30)3 & *(gray!30)\nonumber & *(gray!30)\nonumber & \none & \none & \none & 0_1 & 3 & x & \nonumber & \nonumber & \nonumber \\
    *(gray!30)\nonumber & *(gray!30)\nonumber & *(gray!30)\text{-}6_1 & *(gray!30)\text{-}5_1 & *(gray!30)2 & \none & \none & \none & \text{-}2_1 & 2 & 2 & 2 & \nonumber & \nonumber \\
    \nonumber & \nonumber & \nonumber & \nonumber & \nonumber & \nonumber & \nonumber & \text{-}4_1 & \text{-}3_1 & \text{-}1_1 & 1 & 1 & 1 & 1
\end{ytableau}$$

\end{example}

\subsection{Vertical slant sums}

We now define ballot tableaux on vertical slant sums, which technically are the same poset as horizontal slant sums, but we use a different algorithm to respect the two natural ways to draw it in terms of tableaux.  

\begin{definition}
    Consider a type A vertical slant sum poset.  The \textbf{bottom} boxes, written B, are the boxes in the bottom rectangle to the right of the first column, and the \textbf{top} consists of the remaining boxes (including the entire left hand column).   A \textbf{rectified ballot tableau} for this shape is a labeled order ideal such that the bottom boxes are filled with the unique ballot tableau of its shape on letters $1,2,3,\ldots$, and the top boxes are filled with labels forming a type \akplus ballot tableau.
\end{definition}

\begin{figure}
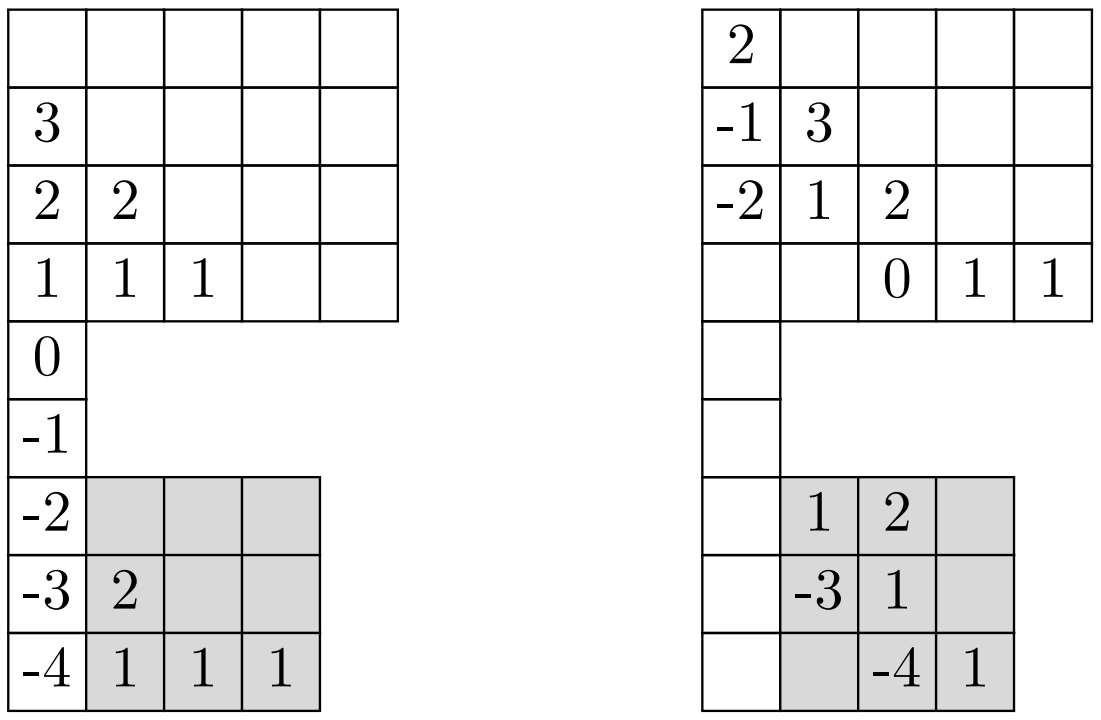
 \label{fig:vertical}
\Yboxdim{0.6cm}

$$\begin{ytableau}
    \nonumber & \nonumber & \nonumber & \nonumber & \nonumber \\
    3 & \nonumber &\nonumber &\nonumber &\nonumber \\
    2 & 2 \nonumber &\nonumber &\nonumber &\nonumber \\
    1 & 1 & 1 & \nonumber &\nonumber \\
    0 \\
    \text{-}1 \\
    \text{-}2 & *(gray!30)\nonumber & *(gray!30)\nonumber & *(gray!30)\nonumber \\
    \text{-}3 & *(gray!30)2 & *(gray!30)\nonumber & *(gray!30)\nonumber \\
    \text{-}4 & *(gray!30)1 & *(gray!30)1 & *(gray!30)1
\end{ytableau}
\hspace{2cm}
\begin{ytableau}
    2 & \nonumber & \nonumber & \nonumber & \nonumber \\
    \text{-}1 & 3 & \nonumber &\nonumber &\nonumber \\
    \text{-}2 & 1 & 2 & \nonumber &\nonumber\\
    \nonumber & \nonumber & 0 & 1 & 1 \\
    \nonumber \\
    \nonumber \\
    \nonumber & *(gray!30)1 & *(gray!30)2 & *(gray!30)\nonumber \\
    \nonumber & *(gray!30)\text{-}3 & *(gray!30)1 & *(gray!30)\nonumber \\
    \nonumber & *(gray!30)\nonumber & *(gray!30)\text{-}4 & *(gray!30)1
\end{ytableau}$$

\caption{A rectified ballot vertical slant sum tableau at left, and a ballot vertical slant sum tableau at right that rectifies to the tableau on the left.}
\end{figure}

An example is shown in Figure \ref{fig:vertical}.
\begin{definition}
    A skew tableau of a vertical slant sum poset is \textbf{ballot} if its JDT rectification is a rectified ballot tableau.
\end{definition}

\begin{definition}
    The \textbf{reading order} for the boxes in a type A vertical slant sum is to read the top boxes in reading order, and then the bottom boxes in reading order.
\end{definition}

\begin{prop}
    A skew tableau for a vertical slant sum poset, formed by an $a_1\times b_1$ type A poset connected to a $a_2\times b_2$ poset by a chain of length $c$, is ballot if and only if its content consists of $0,-1,\ldots,-(a_2+c-1)$, plus numbers $1,2,3,\ldots$, such that:
    \begin{itemize}
        \item There is some $k$ for which $0,-1,-2,\ldots,-k$ appear in the top tableau and the remaining nonopositive numbers appear in the bottom.
        \item The top tableau is type $A^{(k+1)+}$ ballot.
        \item The tableau in the bottom is semistandard and the nonpositive numbers form a vertical strip ordered from greatest to least in reading order.  Moreover, the positive numbers in the bottom form a ballot tableau. 
    \end{itemize}
\end{prop}

The proof is identical to that of Proposition \ref{prop:horizontal} and we omit it.  Similarly, the horizontal algorithm of Theorem \ref{thm:horizontal} is highly analogous to the local algorithm for coswitching in the vertical setting, which we now state below.

\begin{theorem}
    Let $T$ be a skew ballot tableau in a vertical slant sum poset in which $-n$ is the smallest negative number (so $n+1$ is the length of the tail in T), extending a single box containing $x$.   The coswitch of $x,T$ can be computed locally via the following algorithm.
\begin{itemize}
    \item \textbf{Setting 1:} If $-n$ is in B and is after $x$ in reading order, swap $x$ with the largest nonpositive number in B after it in reading order, and then proceed with the type A algorithm past the $2,3,4,\ldots$ entries, starting in Phase 1.
    \item \textbf{Setting 2:} If $x$ is after of $-n$ in reading order, or if $-n$ is in T, switch the $x$ past the $-n,-{n-1},\ldots,0$ in order as in the type \akplus algorithm, and then complete the type \akplus algorithm in the T tableau.
\end{itemize}
\end{theorem}

We similarly omit the proof, as it is identical to that of the horizontal case, where we use the fact that type A switching a box past a vertical strip is the transpose of type A switching past a horiztonal strip \cite{1box_a}.

\section{Future work} \label{sec:future-work}

There are several natural directions and questions arising from this work.  First and foremost, it would be interesting to find a general theory of ballot tableaux, notions of semistandardness, and coswitching for all $d$-complete posets.  It is also natural to ask whether the theory of Schubert curves and the Shapiro--Shapiro theorem still applies in all $d$-complete settings.  

In the type A and type B settings, direct connections to $K$-theory were discovered \cite{1box_a,1box_b}, and there has been some work towards developing a K-theory for $d$-complete posets by Ilango, Pechenik, and Zlatin \cite{dcompletektheory}.   It would therefore be of interest to investigate whether there are natural connections between the K-theory of $d$-complete posets and our generalized coswitching algorithms stated here.

Finally, it would be of interest to develop a crystal base theory for $d$-complete posets, or even just for the situations considered here; crystal operations are coplactic in type A, and a generalized notion of such operations was developed in type B in \cite{typeb_crystals} in order to find a local algorithm for coswitching in type B.  Ideally, the highest weight elements of such a crystal would match the natural notion of ballot tableaux introduced in this paper.  

\bibliographystyle{plain}
\bibliography{refs}

\end{document}